\documentclass[a4paper,11pt,final]{article}
\usepackage{amsmath,amsthm,amssymb,amsfonts}
\usepackage{mathtools} 
\usepackage{bm}
\usepackage{mathrsfs} 
\usepackage{changes} 
\usepackage{url} 
\usepackage[toc,page]{appendix} 
\usepackage[notcite,notref]{showkeys}
\usepackage{enumerate}
\usepackage{enumitem}

\usepackage{cases}

\usepackage{graphicx} 
\usepackage{longtable} 
\usepackage[all,knot,arc,import,poly]{xy}
\usepackage{newfloat} 
\usepackage{float} 
\DeclareFloatingEnvironment[fileext=frm,placement={ht},name=Frame]{algfloat}
\usepackage{caption}
\usepackage{placeins}
\usepackage{tikz}
\usepackage{subfig}
\usepackage{pgfplots}
\usepackage{color}
\usepackage{xcolor} 
\usepackage{array}
\usepackage{booktabs}
\usepackage{grffile}

\usepackage{hyperref}
\usetikzlibrary{patterns}
\usetikzlibrary{calc,trees,positioning,arrows,chains,shapes.geometric,decorations.pathreplacing,decorations.pathmorphing,shapes,matrix,shapes.symbols}
\usetikzlibrary{shapes,backgrounds}
\pgfplotsset{width=13cm,compat=1.14}

\usetikzlibrary{arrows.meta}
\usetikzlibrary{backgrounds}
\usepgfplotslibrary{patchplots}
\usepgfplotslibrary{fillbetween}
\pgfplotsset{%
    layers/standard/.define layer set={%
        background,axis background,axis grid,axis ticks,axis lines,axis tick labels,pre main,main,axis descriptions,axis foreground%
    }{
        grid style={/pgfplots/on layer=axis grid},%
        tick style={/pgfplots/on layer=axis ticks},%
        axis line style={/pgfplots/on layer=axis lines},%
        label style={/pgfplots/on layer=axis descriptions},%
        legend style={/pgfplots/on layer=axis descriptions},%
        title style={/pgfplots/on layer=axis descriptions},%
        colorbar style={/pgfplots/on layer=axis descriptions},%
        ticklabel style={/pgfplots/on layer=axis tick labels},%
        axis background@ style={/pgfplots/on layer=axis background},%
        3d box foreground style={/pgfplots/on layer=axis foreground},%
    },
}

\newcommand{\N}{\mathbb{N}}
\newcommand{\R}{\mathbb{R}}
\newcommand{\inner}[2]{\langle #1\,,\,#2\rangle} 
\newcommand{\norm}[1]{\|{#1}\|}
\newcommand{\normq}[1]{\|{#1}\|^2}

\newcommand{\HH}{{\mathcal{H}}} 

\newcommand{\comenta}[1]{} 

\newcommand{\set}[1]{\{#1\}}

\newcommand{\lab}[1]{\label{#1}}

\newcommand{\bprop}{\begin{proposition}}
\newcommand{\eprop}{\end{proposition}}
\newcommand{\blemm}{\begin{lemma}}
\newcommand{\elemm}{\end{lemma}}
\newcommand{\bdefi}{\begin{definition}}
\newcommand{\edefi}{\end{definition}}
\newcommand{\btheo}{\begin{theorem}}
\newcommand{\etheo}{\end{theorem}}
\newcommand{\bproo}{\begin{proof}}
\newcommand{\eproo}{\end{proof}}
\newcommand{\brema}{\begin{remark}}
\newcommand{\erema}{\end{remark}}
\newcommand{\bassu}{\begin{assumption}}
\newcommand{\eassu}{\end{assumption}}
\newcommand{\bcoro}{\begin{corollary}}
\newcommand{\ecoro}{\end{corollary}}

\newcommand{\benum}{\begin{enumerate}[label = \emph{(\alph*)}]}
\newcommand{\eenum}{\end{enumerate}}

\newcommand{\mgap}{\vspace{.1in}}

\newcommand{\beq}{\begin{equation}}
\newcommand{\eeq}{\end{equation}}

\DeclareMathOperator{\dom}{dom}

\DeclareMathOperator*{\argmin}{argmin}

\DeclareMathOperator{\prox}{\mbox{prox}}

\newtheorem{theorem}{Theorem}[section] 
\newtheorem{lemma}[theorem]{Lemma}
\newtheorem{corollary}[theorem]{Corollary}
\newtheorem{proposition}[theorem]{Proposition}
\newtheorem{remark}[theorem]{Remark}
\newtheorem{definition}[theorem]{Definition}
\newtheorem{assumption}[theorem]{Assumption}
\newtheorem{example}[theorem]{Example}

\usepackage[ruled]{algorithm2e}
\SetKwInput{KwInput}{Input}

\usepackage[T1]{fontenc}
\usepackage[utf8]{inputenc}
\usepackage[portuguese,english]{babel} 

\DeclareMathOperator*{\minimize}{minimize} 

\makeatletter
\def\widebreve#1{\mathop{\vbox{\m@th\ialign{##\crcr\noalign{\kern\p@}%
  \brevefill\crcr\noalign{\kern0.1\p@\nointerlineskip}%
  $\hfil\displaystyle{#1}\hfil$\crcr}}}\limits}

\def\brevefill{$\m@th \setbox\z@\hbox{}%
 \hfill\scalebox{0.7}{\rotatebox[origin=c]{90}{(}} \kern4pt $}
\makeatletter

\definechangesauthor[name={M. Marques Alves}, color=blue]{M}
\definechangesauthor[name={Raul}, color=green!50!black]{R}
\definechangesauthor[name={Juan}, color=green!50!black]{J}

\begin{document}
\title{On the hybrid proximal extragradient and Tseng's modified forward-backward-forward algorithms in set-constrained and composite strongly quasiconvex optimization}
\author{Maicon Marques Alves\thanks{Departamento de Matem\'atica, Universidade Federal de Santa Catarina, Florian\'opolis, Brazil, 88040-900 ({\tt maicon.alves@ufsc.br}), ORCID-ID: 0000-0001-5734-6959.}
\and
Sorin-Mihai Grad\thanks{Faculty of Mathematics, University of Duisburg-Essen, Thea-Leymann-Str. 9, 45127 Essen, Germany ({\tt sorin-mihai.grad@uni-due.de}), ORCID-ID: 0000-0002-1139-7504.}
\thanks{Department of Mathematics, Babe\c s-Bolyai University, Cluj-Napoca, Kog\u{a}lniceanu Street, No. 1, 400084 Cluj-Napoca, Romania}
\and
Titus Pinta\thanks{Faculty of Mathematics, University of Duisburg-Essen, Thea-Leymann-Str. 9, 45127 Essen, Germany  ({\tt titus.pinta@uni-due.de}), ORCID-ID: 0000-0002-7027-4774.}}

\maketitle
\pagestyle{plain}

\begin{abstract}
We propose an inexact (relative-error) hybrid proximal extragradient algorithm for solving set-constrained and composite smooth strongly quasiconvex optimization problems. For the set-constrained case, we prove linear convergence of the hybrid proximal extragradient algorithm and also derive a version of the Tseng's modified forward-backward-forward method (which also converges linearly) when the objective function has a Lipschitz-continuous gradient and the feasible set is simple to project onto. For the composite case, under the assumption that the prox-friendly convex component of the objective function has a uniformly bounded subdifferential, we obtain a sublinear rate of convergence. A version of the Tseng's modified forward-backward-forward method is delivered in the composite case, too. The proposed iterative methods are then extended to the nonsmooth case for both set-constrained and composite optimization problems by means of the strong subdifferential of the involved strongly quasiconvex function.  Numerical experiments illustrate the theoretical achievements.\\

%
%
%
%
%
\end{abstract}

\pagestyle{plain}

\section{Introduction} \lab{sec:int}

We consider the set-constrained optimization problem
\begin{align} \label{eq:prob}
\displaystyle{\minimize_{x\in C} f(x)},
\end{align}
where $f:\HH \to \R$ is a \emph{strongly quasiconvex} Fr\'echet differentiable real function defined on a Hilbert space $\HH$, and $C\subseteq \HH$ is a nonempty closed and convex set (see Section \ref{sec:basic} below for more details on notation). Further, we extend our investigations to the \textit{composite} optimization problem
\begin{align} \lab{eq:probc}
\displaystyle{\minimize_{x\in \HH}\ \{f(x) + g(x)\}},
\end{align}
where $f$ is as described above, and $g:\HH \to \overline{\R} = \R\cup \{\pm \infty\}$ is convex with a uniformly bounded subdifferential (typically a Lipschitz-continuous function).

\mgap

\noindent
{\bf Main contributions.} Our main results can be summarized as follows.
\begin{itemize}
\item[(i)] We first propose a general iterative framework (Algorithm \ref{alg:main} below) for solving the set-constrained optimization problem \eqref{eq:prob} based on the hybrid proximal extragradient (HPE) method, extending in this way its applicability to
nonconvex (actually strongly quasiconvex) optimization problems. We prove that the sequences generated by Algorithm \ref{alg:main} converge linearly to the (unique) optimal solution to \eqref{eq:prob}. We also study the iteration-complexity of our HPE algorithm for finding critical points to \eqref{eq:prob}.

\item[(ii)] Assuming that the gradient of $f$ is Lipschitz-continuous, we propose a projected gradient type method for solving \eqref{eq:prob} based on the celebrated Tseng's modified forward-backward-forward (FBF) splitting method, see Algorithm \ref{alg:tseng} below. As it builds on Algorithm \ref{alg:main}, it inherits its linear convergence properties and iteration-complexity.

\item[(iii)] For the composite problem \eqref{eq:probc}, we also propose a HPE-type iterative framework (Algorithm \ref{alg:main02} below) and, as an application, a Tseng's modified FBF method (see Algorithm \ref{alg:tsengc}). For both these algorithms, sublinear convergence rates for finding approximate solutions to \eqref{eq:probc} are established.

\item[(iv)] When the function $f$ is not necessarily smooth, the proposed HPE methods can be transformed into subgradient type ones by employing the strong subdifferential, see Algorithm \ref{alg:ns} for solving \eqref{eq:prob} and Algorithm \ref{alg:main02ns} for solving \eqref{eq:probc} below. Similar linear convergence properties and iteration-complexity are derived for these methods, too.
\end{itemize}

\mgap

\noindent
{\bf Related work.}
The initial HPE algorithm was proposed for solving monotone inclusions in \cite{SS99b} and further investigated in \cite{MS10}, where it was revealed to be related to the celebrated Tseng's modified FBF method, originally proposed in~\cite{Tse00} for solving structured monotone inclusions. The HPE approach was extended to splitting methods in \cite{eck.yao-rel.mp17}, for the Douglas-Rachford algorithm, and, more recently, in \cite{ALN} as a general framework for inexact splitting algorithms with relative errors, that provides HPE versions for the celebrated Chambolle-Pock and Davis-Yin algorithms. For a detailed discussion on the development of the HPE framework we refer to \cite[Section 1.1]{ALN}. However, none of these methods can be directly specialized for solving \eqref{eq:prob} (or \eqref{eq:probc}) as considered in our paper because, when $f$ is not convex, the set-valued map $\nabla f + N_C$ is not monotone.

\mgap

\noindent
{\bf Organization of the paper.} In Section \ref{sec:basic}, we present some basic and preliminary results. In Section \ref{sec:main}, we develop the proposed HPE framework for solving the set-constrained optimization problem \eqref{eq:prob} and study its convergence and iteration-complexity proprieties. In Section \ref{sec:tseng}, we apply the results of the previous section to design a Tseng's modified FBF algorithm for solving \eqref{eq:prob} (assuming that the gradient of $f$ is Lipschitz-continuous). Sections \ref{sec:main02} and \ref{sec:tseng02} are devoted to the presentation and study of HPE and Tseng's modified FBF algorithms for solving \eqref{eq:probc}, respectively. Sections \ref{sec:ns} and \ref{sec:ns} are devoted to the presentation and study of HPE algorithms for solving \eqref{eq:prob} \eqref{eq:probc}, respectively, in the nonsmooth case. In Section \ref{sec:ne}, we present computational results of numerical experiments on fractional programming problems.


\section{Preliminaries and basic results} \lab{sec:basic}

Let the real Hilbert space $\HH$ with the corresponding scalar product $\langle \cdot, \cdot \rangle$ and norm $\|\cdot\|$. The identity mapping on $\HH$ is denoted by $I:\HH \to \HH$. When $K\subseteq \HH$, we denote its \textit{normal cone} at $x\in K$ by $N_K(x)= \{z\in \HH: \langle z, y-x \rangle\leq 0$ $\forall y\in \HH\}$.

A function $f:\HH\rightarrow \overline{\R}=\R\cup \{\pm \infty\}$ is called \emph{proper} when its \emph{effective domain} $\dom f:=\{x\in \HH:~f(x)<+\infty\}$ is not empty and $f(x)>-\infty$ for all $x \in \HH$.  The \emph{(convex) subdifferential} of $f$ at $x\in \dom f$ is $\partial f(x)=\{z\in \HH: f(y)-f(x)\geq \langle z,y-x\rangle$ $\forall y\in \HH\}$. The subdifferential of $f$ is said to be \textit{uniformly bounded} when there exists a constant $M > 0$ such that for all $x\in \dom f$ one has $\norm{u}\leq M$ for all $u\in \partial f(x)$. When $f$ is Fr\'echet differentiable at $x\in \dom f$, its \textit{gradient} at $x$ is denoted by $\nabla f(x)$.
We say that $\nabla f$ is \textit{$L$-Lipschitz-continuous} on $K\subseteq \HH$ when there exists an $L > 0$ such that
$\norm{\nabla f(x) - \nabla f(y)}\leq L\norm{x - y}$ for all $x,y\in K$, while $f$ is \textit{$L$-Lipschitz-continuous} on $K$ when there exists an $L > 0$ such that
$|f(x) - f(y)|\leq L\norm{x - y}$ for all $x, y\in K$. The \textit{sublevel set of $f$ at level $r\in \R$} is denoted by $S_{r}f=\{x\in \HH: f(x)\leq r\}$. When $K\subseteq \dom f$ is a nonempty, convex set, and $\gamma >0$, $f$ is said to be
\begin{itemize}
 \item[$(i)$] \textit{convex}, when for every $x, y \in \HH$
$$f(t x + (1-t)y) \leq t f(x) + (1 - t) f(y)\quad \forall t \in (0, 1);$$

\item[$(ii)$] \textit{$\gamma$-strongly quasiconvex} on $K$, when for every $x, y \in \HH$
$$f(t x + (1-t)y) \leq \max\{f(x), f(y)\} - t(1 -t) \frac{\gamma}{2} \lVert x - y \rVert^{2}\quad \forall t \in (0, 1).$$
\end{itemize}
When $K=\dom f$, we drop the ``on $K$'' part from the name above. Also, when $\gamma$ is clear in the context or not relevant, we simply say that $f$ is strongly quasiconvex. For a recent survey on strongly quasiconvex functions defined in finitely dimensional spaces we refer to \cite{grad2024review}. One can find in \cite[Theorem 3.1]{GLM26} sufficient hypotheses for a strongly quasiconvex function to have a unique minimizer over a closed convex set.

When $K\subseteq \HH$ is a nonempty, convex and closed and $f:\HH\to \overline\R$ is proper and fulfills $K \cap \dom f \neq \emptyset$, the \textit{proximal (proximity) operator on $K$ of parameter $\beta > 0$} of $f$ at $x \in \HH$ is $\prox_{\beta f}(K, \cdot): \HH \rightrightarrows \HH$,
$$ \prox_{\beta f} (K, x) = \argmin\limits_{y \in K} \left\{f(y) + \frac{1}{2 \beta} \lVert y - x \rVert^{2} \right\}.
$$
If $K = \HH$, we write $\prox_{\beta f}(x)$ instead of $\prox_{\beta f} (\HH, x)$ for any $x\in \HH$. Consequently, $\prox_{\beta f} (K, \cdot) = \prox_{\beta f + \delta_K} (\cdot)$, where $\delta_K:\HH\to \overline \R$ is the \textit{indicator function} of set $K$, defined as $\delta_K(x)=0$ when $x\in K$ and $\delta_K(x)=+\infty$ when $x\notin K$. When $f$ is proper, convex and lower semicontinuous, $\prox_{\beta f}$ turns out to be a single-valued operator (see, for instance, \cite[Proposition 12.15]{BC11}), otherwise it is a set-valued mapping that can also take empty values.

Given $f:\HH\to \overline\R$ proper and $C\subseteq \HH$ a nonempty, convex and closed subset of its domain such that $f$ is Fr\'echet differentiable on $C$, it is well-known (see e.g., \cite{RW98}) that an optimal solution $x^*$ to \eqref{eq:prob} satisfies the variational inequality $\inner{\nabla f(x^*)}{z - x^*}\geq 0$ for all $z\in C$ or, equivalently, that $x^*$ is a solution of the generalized equation
\begin{align} \lab{eq:vip}
0 \in \nabla f(x) + N_C(x).
\end{align}
We call the solutions of \eqref{eq:vip} \textit{critical points} to \eqref{eq:prob}.  Similarly, a necessary optimality condition for characterizing an optimal solution $x\in \HH$ to \eqref{eq:probc} is (see, e.g., \cite[Proposition 1.30(ii)]{Mordukhovich2018Book})
\begin{align} \lab{eq:critp}
0 \in \nabla f(x) + \partial g(x).
\end{align}
The elements $x\in \HH$ satisfying the generalized equation \eqref{eq:critp} will be refered to as \textit{critical points} of \eqref{eq:probc}.

Some preliminary results required in our study follow.

\bprop[\cite{VNC}]
\lab{pr:separ}
Let $f\colon \dom f \to \R$ be differentiable on $\dom f \subseteq \HH$. Then $f$ is \emph{$\gamma$-strongly quasiconvex} on a subset $K$ of its domain if and only if
for all $x, y\in K$, we have
\begin{align*}
\inner{\nabla f(y)}{y - x}\geq  \dfrac{\gamma}{2}\normq{x - y}
\quad \mbox{whenever} \quad f(x)\leq f(y).
\end{align*}
\eprop

\begin{lemma}\label{lm:min} {[Titu's Lemma / Sedrakyan's Inequality]}
 Given $a,b\geq 0$ with $a + b > 0$ and $c\in \mathbb{R}_+$, we have
 \begin{align*}
  \min\{a s^2 + b t^2  \mid s,t\geq 0\;\;\mbox{and}\;\; s + t \geq c\} = \frac{ab}{a + b} c^2.
 \end{align*}
\end{lemma}

\section{A relative-error HPE algorithm for smooth set-constrained strongly quasiconvex optimization}
\lab{sec:main}

In this section, we consider the set-constrained optimization problem
\begin{align} \lab{eq:probm}
\displaystyle{\minimize_{x\in C} f(x)},
\end{align}
where the following \textit{standing hypotheses} are assumed to hold
\begin{itemize}
\item[A1.] 
the objective function $f\colon K\to \R$ is Fr\'echet differentiable and, for some $\gamma >0$, $\gamma$-\emph{strongly quasiconvex} on a nonempty convex subset $K\subseteq \HH$, fulfilling
\begin{equation}\label{eq1}
\left.
\begin{array}{l}
(t_k)_k\subset\mathbb{R},\  t_k \rightarrow + \infty\\
(v_k)_k \subset K,\ v_k \rightharpoonup v\\
(f(t_k v_k))_k \text{ is bounded from above}
\end{array}\right\} \ \Rightarrow \| v_k - v \| \rightarrow 0;
\end{equation}

\item[A2.] 
the nonempty set $C \subseteq K$ is closed and convex.
\end{itemize}

\mgap

\begin{remark}\lab{rm:ab}
Recall that under assumptions $A1$ and $A2$ above, \cite[Theorem 3.1]{GLM26} states that there exists a unique \textit{optimal solution} to \eqref{eq:probm}, let us denote it by $x^*\in C$. Note that \eqref{eq1} is automatically fulfilled in finitely dimensional spaces (see, e.g., \cite[Corollary 3]{Lara2022Existence}) and when the domain of $f$ is bounded. Other instances when it is fulfilled can be found in \cite[Chapter 15]{ABM}.
\end{remark}

\mgap

Our main goal in this section is to introduce and study a relative-error HPE algorithm for numerically solving \eqref{eq:probm} (see Algorithm \ref{alg:main} below and the remarks following it). The main results of this section are Proposition \ref{pr:linear}, establishing the linear convergence of the sequence $(x_k)_k$ generated by Algorithm \ref{alg:main}, Corollary \ref{cor:rates}, on the linear convergence of the additional sequence $(y_k)_k$ as well as of the sequence defined by the ``residuals'' $(\nabla f(y_k) + u_k)_k$ and Proposition \ref{pr:comp}, which delivers an the iteration-complexity statement on Algorithm \ref{alg:main} for determining \textit{approximate critical points} for \eqref{eq:probm} -- see \eqref{eq:apprx} below.

\mgap

The HPE algorithm we propose for solving \eqref{eq:probm} follows. For more on this class of algorithms (in the convex framework) we refer to \cite{MS10, SS99b}.

\mgap

\begin{algorithm}[H] \label{alg:main}
\caption{An inexact relative-error HPE algorithm for solving the \emph{strongly quasiconvex} problem \eqref{eq:probm}}
\SetAlgoLined
\KwInput{$x_0 \in \HH$ and $\sigma \in [0,1)$.}
\For{$k = 1, 2,\dots$}{
 Choose $\lambda_k > 0$ and find a pair $(y_k, u_k)\in \HH\times \HH$ such that
  \begin{align}
\begin{aligned} \lab{eq:wood}
\begin{cases}
 u_k \in N_C(y_k),\\[2mm]
 \norm{\lambda_k\big(\nabla f(y_k) + u_k\big) + y_k - x_{k-1}}\leq  \sigma\norm{y_k - x_{k-1}}.
\end{cases}
\end{aligned}
 \end{align}
\\
Set
\begin{align}\lab{eq:wood02}
 x_k = x_{k-1} - \lambda_k\big(\nabla f(y_k) + u_k\big).
\end{align}
 }
\end{algorithm}

\mgap

Next we make some comments regarding Algorithm \ref{alg:main}.
\begin{remark}\label{re1}
\begin{enumerate}[label = (\roman*)]
\item As mentioned before, Algorithm \ref{alg:main} is a special instance of the more general HPE algorithm for monotone inclusions studied, e.g., in \cite{MS10, SS99b}. Since the set-valued map $T \coloneqq \nabla f + N_C$ is not assumed to be monotone (because $f$ is not necessarily convex), in principle, the HPE algorithm given in \cite{MS10, SS99b} does not automatically work for solving \eqref{eq:probm}. What we will show next in this section is that, essentially, the strong quasiconvexity assumption imposed on $f$ (see assumption $A1$ above) allows proving interesting convergence and iteration-complexity results for the HPE version presented in Algorithm \ref{alg:main} for solving \eqref{eq:probm}.

\item Notice that taking $\sigma = 0$ in \eqref{eq:wood} gives $u_k \in N_C(y_k)$ (for $k\in \N$) and
$y_k = x_{k-1} - \lambda_k \big(\nabla f(y_k) + u_k\big)$ and, by \eqref{eq:wood02}, $x_k = y_k$. Hence, in the (exact) case $\sigma = 0$, the next iterate $x_k$ is a solution of the inclusion-equation system
\begin{equation}\lab{eq:inceq}
\left\{
\begin{array}{l}
u_k \in N_C(x_k)\\
\lambda_k \big(\nabla f(x_k) + u_k\big) + x_k - x_{k-1} = 0.
\end{array}\right.
\end{equation}
Note also that \eqref{eq:inceq} is a necessary optimality condition for
\begin{align} \lab{eq:eprox}
 x_k \in \prox_{\lambda_k f}\,(C, x_{k-1}) \coloneqq \argmin_{x\in C}\,\left(f(x) + \dfrac{1}{2\lambda_k}\normq{x - x_{k-1}}\right).
\end{align}
(It was proven in~\cite[p. 902]{Lara2022Existence} that $\prox_{\lambda_k f}\,(C, x_{k-1})\neq \emptyset$ under strong quasiconvexity hypotheses on $f$, and, moreover, in \cite[Corollary 5]{Lara2022Existence} one can find a hypothesis that guarantees that the proximal operator is single-valued for not necessarily convex functions.) As a consequence of the above discussion, we conclude that Algorithm \ref{alg:main} is a generalization of the exact proximal-point (PP) algorithm~\cite[Algorithm 1]{Lara2022Existence} for solving \eqref{eq:probm} (under Assumptions A1 and A2 above on $f$ and C, respectively).

\item As seen above, Algorithm \ref{alg:main} is a generalization (an inexact version, to be more precise) of the exact PP algorithm $x_k \in \prox_{\lambda_k f}\,(C, x_{k-1})$ for solving smooth set-constrained strongly quasiconvex optimization problems (see \cite[Algorithm 1]{Lara2022Existence}). In this paper, we are particularly interested in the cases where the proximal-point operator
$\prox_{\lambda_k f}\,(C, \cdot)$ is hard to evaluate and so the exact PP is not an option. Recipes on how
to compute a pair $(y_k, u_k)$ satisfying \eqref{eq:wood} in the general case $\sigma\in [0,1)$ depend on the particular structure of the objective function $f$ and of the feasible set $C$ in \eqref{eq:probm} -- see Section \ref{sec:tseng} below for an application.

\item Algorithm \ref{alg:main} can be applied as a practical method when an auxiliary algorithm is available to deliver a pair $(y_k, u_k)$ that satisfies \eqref{eq:wood}, and it also provides an iterative framework for designing and analyzing more concrete computational schemes. The latter idea will be explored further in Section \ref{sec:tseng}, where we develop a forward-backward-forward (FBF) splitting algorithm based on Tseng's modified FBF method, under the additional assumption that
$f$ has a Lipschitz-continuous gradient $\nabla f$.
\end{enumerate}
\end{remark}

\subsection{Convergence and iteration-complexity analysis of Algorithm \ref{alg:main}}
\lab{subsec:ca}

In this subsection, we present the main results on the linear convergence and iteration-complexity of Algorithm \ref{alg:main} for computing approximate optimal solutions to \eqref{eq:probm}. The main results are summarized in Propositions \ref{pr:linear}-\ref{pr:allrates} and Corollary \ref{cor:rates}, on linear convergence, and Proposition \ref{pr:comp} on the iteration-complexity of Algorithm \ref{alg:main} for computing approximate critical points for \eqref{eq:probm}.

\blemm \lab{lm:equiv}
Consider the sequences generated by \emph{Algorithm \ref{alg:main}}. Then, for all $k\geq 1$, one has
\begin{align*}
(1 - \sigma)\norm{y_k - x_{k-1}}\leq \norm{\lambda_k\big(\nabla f(y_k) + u_k\big)}
\leq (1 + \sigma)\norm{y_k - x_{k-1}}.
\end{align*}
\elemm
\bproo
The proof follows from the inequality in \eqref{eq:wood} combined with a simple argument based on the triangle inequality.
\eproo

\mgap

Nex we prove that the sequence $(x_k)_k$, generated by Algorithm \ref{alg:main}, is Fej\'er-monotone.

\bprop[Fej\'er-monotonicity]
\lab{pr:fejer}
Let $(x_k)_k$, $(y_k)_k$ and $(\lambda_k)_k$ be generated by \emph{Algorithm \ref{alg:main}}, $x^*$ be the
\emph{(}unique\emph{)} optimal solution to \eqref{eq:probm} and assume that
\begin{align} \lab{ass:lamb}
 \lambda_k\geq \underline{\lambda} >0 \quad \mbox{for all} \quad k\geq 1.
 \end{align}
 Then, for all $k\geq 1$, one has
\begin{align*}
\normq{x^* - x_{k-1}} - \normq{x^* - x_k} \geq (1 - \sigma^2)\normq{y_k - x_{k-1}} + \underline{\lambda} \gamma
\normq{x^* - y_k}.
\end{align*}
\eprop
\bproo
Using twice the identity $\normq{v} - \normq{w} = \normq{v - w} + 2\inner{v - w}{w}$ with
$v = x^* - x_{k-1}$ and $w = x^* - x_k$,  and $v = y_k - x_{k-1}$ and $w = y_k - x_k$, we obtain, respectively,
\begin{align} \lab{eq:flamen}
\begin{aligned}
\normq{x^* - x_{k-1}} - \normq{x^* - x_k} &= \normq{x_k - x_{k-1}} + 2\inner{x_k - x_{k-1}}{x^* - x_k},\\
\normq{y_k - x_{k-1}} - \normq{y_k - x_k} &= \normq{x_k - x_{k-1}} + 2\inner{x_k - x_{k-1}}{y_k - x_k}.
\end{aligned}
\end{align}
Subtracting both identities in \eqref{eq:flamen} we then find
\begin{align*}
\normq{x^* - x_{k-1}} - \normq{x^* - x_k} = \normq{y_k - x_{k-1}} - \normq{y_k - x_k} +
2\inner{x_k - x_{k-1}}{x^* - y_k}
\end{align*}
which in turn combined with the inequality in \eqref{eq:wood} and \eqref{eq:wood02} yields
$$\normq{x^* - x_{k-1}} - \normq{x^* - x_k} = \normq{y_k - x_{k-1}} - \normq{\lambda_k\big(\nabla f(y_k) + u_k\big) + y_k - x_{k-1}}$$
\begin{equation} \lab{eq:vasco}
+2\lambda_k\inner{\nabla f(y_k) + u_k}{y_k - x^*}\geq (1 - \sigma^2)\normq{y_k - x_{k-1}} + 2\lambda_k\inner{\nabla f(y_k) + u_k}{y_k - x^*}.
\end{equation}
Since $x^*$ is the optimal solution of \eqref{eq:probm} and $y_k\in C$ we have $f(x^*)\leq f(y_k)$ for all $k\geq 1$. Hence, from Proposition \ref{pr:separ}, it follows that
\begin{align} \lab{eq:flumi}
\inner{\nabla f(y_k)}{y_k - x^*}\geq \dfrac{\gamma}{2}\normq{x^* - y_k}.
\end{align}
On the other hand, since $u_k \in N_C(y_k)$ (see \eqref{eq:wood}) and $x^*\in C$ we also have
\begin{align} \lab{eq:botaf}
\inner{u_k}{y_k - x^*}\geq 0.
\end{align}
Putting \eqref{eq:vasco}--\eqref{eq:botaf} together and using \eqref{ass:lamb} we find
\begin{align*}
\normq{x^* - x_{k-1}} - \normq{x^* - x_k} \geq (1 - \sigma^2)\normq{y_k - x_{k-1}} + \underline{\lambda} \gamma
\normq{x^* - y_k}.
\end{align*}
\eproo

\mgap

In the next statement we show that any sequence $(x_k)_k$ generated by Algorithm \ref{alg:main} converges linearly to the unique optimal solution to our minimization problem \eqref{eq:probm}. Linear convergence results for the sequences $(y_k)_k$ and for the ``residuals'' $(\nabla f(y_k) + u_k)_k$ are presented in Proposition \ref{pr:allrates} (see also Corollary \ref{cor:rates}).

\bprop[On the linear convergence of Algorithm \ref{alg:main}]
\lab{pr:linear}
Let $(x_k)_k$ be generated by \emph{Algorithm \ref{alg:main}}, and assume that condition \eqref{ass:lamb} holds. Then, for all $k\geq 1$,
\begin{align*}
\normq{x^* - x_k}\leq (1 - \theta)\normq{x^* - x_{k-1}},
\end{align*}
where
\begin{align} \lab{def:theta}
\theta \coloneqq
\dfrac{(1 - \sigma^2)\underline{\lambda}\gamma}{1 - \sigma^2 + \underline{\lambda}\gamma}\in (0, 1).
\end{align}
\eprop
\bproo By combining Proposition \ref{pr:fejer} and Lemma \ref{lm:min}
(with $a = 1 - \sigma^2$ and $b = \underline{\lambda}\gamma$ and $c = \norm{x^* - x_{k-1}}$) we get, for all $k\geq 1$,
\begin{align*}
\normq{x^* - x_{k-1}} - \normq{x^* - x_k} \geq \theta \normq{x^* - x_{k-1}},
\end{align*}
where $\theta\in (0, 1)$ is as in \eqref{def:theta},
which is clearly equivalent to the desired inequality.
\eproo

\mgap

\bprop \lab{pr:allrates}
Let $(x_k)_k$, $(y_k)_k$ and $(u_k)_k$ be generated by \emph{Algorithm \ref{alg:main}}, and assume that condition \eqref{ass:lamb}
holds. Then one has for all $k\geq 1$
\begin{enumerate}[label = \emph{(\alph*)}]
\item \lab{allrates:seg}
\begin{align*}
\norm{x^* - y_k}\leq \min\left\{\dfrac{1}{\sqrt{\underline{\lambda}\gamma}}, 1 + \dfrac{1}{\sqrt{1 - \sigma^2}}\right\} \norm{x^* - x_{k-1}};
\end{align*}
\item \lab{allrates:ter}
$u_k\in N_C(y_k)$ and
\begin{align*}
\norm{\nabla f(y_k) + u_k}\leq \sqrt{\dfrac{1 + \sigma}{1 - \sigma}}\dfrac{\norm{x^* - x_{k-1}}}{\underline{\lambda}}.
\end{align*}
\end{enumerate}
\eprop
\bproo
$(a)$ Direct use of Proposition \ref{pr:fejer} yields
\begin{align} \lab{eq:juven}
\norm{x^* - y_k} \leq \dfrac{1}{\sqrt{\underline{\lambda}\gamma}}\norm{x^* - x_{k-1}}, \qquad
\norm{y_k - x_{k-1}} \leq \dfrac{1}{\sqrt{1 - \sigma^2}}\norm{x^* - x_{k-1}}.
\end{align}
On the other hand, by the triangle inequality and the second inequality in \eqref{eq:juven} we find
\begin{align*}
 \norm{x^* - y_k} &\leq \norm{x^* - x_{k-1}} + \norm{y_k - x_{k-1}}\leq \left(1 + \dfrac{1}{\sqrt{1- \sigma^2}}\right)\norm{x^* - x_{k-1}},
\end{align*}
which, in turn, when combined with the first inequality in \eqref{eq:juven} yields the desired result.

\mgap

$(b)$ The inclusion follows from Algorithm \ref{alg:main}, more precisely from \eqref{eq:wood}. To prove the inequality, note that from Lemma \ref{lm:equiv}, condition \eqref{ass:lamb} on $(\lambda_k)_k$ and the second inequality in \eqref{eq:juven} we obtain
\begin{align*}
\norm{\nabla f(y_k) + u_k} &\leq \dfrac{(1+\sigma)\norm{y_k - x_{k-1}}}{\underline{\lambda}}\leq \dfrac{1+\sigma}{\sqrt{1 -\sigma^2}}\dfrac{\norm{x^* - x_{k-1}}}{\underline{\lambda}},
\end{align*}
which is obviously equivalent to the desired inequality.
\eproo

\mgap
\begin{remark}
In Proposition \ref{pr:allrates}$(b)$ one should note that the elements of sequence $(u_k)_k$ satisfy not only $u_k\in N_C(y_k)$ for all $k\geq 1$ but also the inequality in \eqref{eq:wood}, as they are generated by Algorithm \ref{alg:main}. However, in order not to overcomplicate the statement, we opted not to explicitly state it there (although it is implicitly fulfilled, due to the hypothesis).
\end{remark}

\mgap

\bcoro[On the linear convergence of Algorithm \ref{alg:main}]
\lab{cor:rates}
Let $(x_k)_k$, $(y_k)_k$ and $(u_k)_k$ be generated by \emph{Algorithm \ref{alg:main}}, $\theta\in (0, 1)$ as in \eqref{def:theta}, $d_0 \coloneqq \norm{x^* - x_0} $, and assume that condition \eqref{ass:lamb} holds. Then
\begin{enumerate}[label = \emph{(\alph*)}]
\item \lab{rates:seg}
for all $k\geq 0$,
\begin{align*}
\norm{x^* - x_k}\leq (1 - \theta)^{k/2}d_0;
\end{align*}
\item \lab{rates:ter}
for all $k\geq 1$,
\begin{align*}
\norm{x^* - y_k}\leq \min\left\{\dfrac{1}{\sqrt{\underline{\lambda}\gamma}}, 1 + \dfrac{1}{\sqrt{1 - \sigma^2}}\right\} (1 - \theta)^{(k - 1)/2}\,d_0;
\end{align*}
\item \lab{rates:qua}
for all $k\geq 1$, one has $u_k\in N_C(y_k)$ and
\begin{align*}
\norm{\nabla f(y_k) + u_k}\leq
\sqrt{\dfrac{1 + \sigma}{1 - \sigma}}\left(\dfrac{(1 - \theta)^{(k - 1)/2}}{\underline{\lambda}}\right)\,d_0.
\end{align*}
\end{enumerate}
\ecoro
\bproo
$(a)$ This is a direct consequence of Proposition \ref{pr:linear} and the definition of $d_0$.

$(b)$ The result follows from $(a)$ and Proposition \ref{pr:allrates}\emph{\ref{allrates:seg}}.

$(c)$ The result follows from $(a)$ and Proposition \ref{pr:allrates}\emph{\ref{allrates:ter}}.
\eproo

\mgap

\noindent
{\bf On computing approximate critical points of \eqref{eq:probm}.} Motivated by the approach in~\cite{MS10}, one can consider the problem of analyzing the iteration-complexity of Algorithm \ref{alg:main} for computing approximate solutions of \eqref{eq:vip} in the following sense: for a given tolerance $\rho > 0$, one wishes to estimate the number of steps required by Algorithm \ref{alg:main} to find a pair $(y, u)\in C \times \HH$ such that
\begin{align}\lab{eq:apprx}
u\in N_C(y),\quad \norm{\nabla f(y) + u}\leq \rho.
\end{align}
An $y\in C$ satisfying \eqref{eq:apprx} is said to be an \textit{approximate critical point} of \eqref{eq:probm}. Note that if we set $\rho = 0$ in \eqref{eq:apprx}, then clearly $x \coloneq y$, where $y$ solves \eqref{eq:apprx}, satisfies \eqref{eq:vip}.

\mgap

The next result is exactly about the issue we just discussed above: the number of steps needed by Algorithm \ref{alg:main} in order to find approximate solutions (critical points) to \eqref{eq:vip} according to \eqref{eq:apprx}.

\mgap

\bprop[On the iteration-complexity of Algorithm \ref{alg:main} to find critical points]
\lab{pr:comp}
Consider \emph{Algorithm \ref{alg:main}} for solving \eqref{eq:probm} \emph{(}under the Assumptions \emph{A1} and \emph{A2} above\emph{)}. Also, assume that condition \eqref{ass:lamb} holds for $(\lambda_k)_k$ and let $d_0 \coloneqq \norm{x^* - x_0}$.
Then, for a given tolerance $\rho > 0$, \emph{Algorithm \ref{alg:main}} finds a pair $(y, u)\in \HH\times \HH$ satisfying \eqref{eq:apprx} in at most
\begin{align}\lab{eq:kstar}
k^* \coloneqq 1 + \left\lceil \left( \dfrac{1}{1 - \sigma^2} + \dfrac{1}{\underline\lambda \gamma} \right) \log^+
\left(\left[\dfrac{1 + \sigma}{1 - \sigma}\right]\dfrac{d_0^2}{\underline{\lambda}^2\rho^2}\right) \right\rceil
\end{align}
iterations.
\eprop
\bproo
Consider the sequences $(x_k)_k$, $(y_k)_k$ and $(u_k)_k$ generated by \emph{Algorithm \ref{alg:main}}, and assume that, for some $k\geq1$, the inequality in \eqref{eq:apprx} still does not hold with $(y, u) = (y_k, u_k)$ i.e., assume that
\begin{align*}
\norm{\nabla f(y_k) + u_k} > \rho.
\end{align*}
(Note that the inclusion in \eqref{eq:apprx} always holds true with $(y, u) \coloneqq (y_k, u_k)$, see \eqref{eq:wood}.)
Then by the inequality in Corollary \ref{cor:rates}\emph{\ref{rates:qua}} we get
\begin{align*}
\rho < \sqrt{\dfrac{1 + \sigma}{1 - \sigma}}\left(\dfrac{(1 - \theta)^{(k - 1)/2}}{\underline{\lambda}}\right)\,d_0
\end{align*}
which, in turn, implies (after some simple computation combined with the standard inequality
$\log(1/(1 - \theta))\geq \theta$)
\begin{align*}
k - 1 < \dfrac{1}{\theta} \log \left(\left[\dfrac{1 + \sigma}{1 - \sigma}\right]\dfrac{d_0^2}{\underline{\lambda}^2\rho^2}\right)= \left( \dfrac{1}{1 - \sigma^2} + \dfrac{1}{\underline\lambda \gamma} \right) \log
\left(\left[\dfrac{1 + \sigma}{1 - \sigma}\right]\dfrac{d_0^2}{\underline{\lambda}^2\rho^2}\right),
\end{align*}
where we also used the definition of $\theta \in (0, 1)$,
and so
\begin{align*}
k \leq \left\lceil\left( \dfrac{1}{1 - \sigma^2} + \dfrac{1}{\underline\lambda \gamma} \right) \log
\left(\left[\dfrac{1 + \sigma}{1 - \sigma}\right]\dfrac{d_0^2}{\underline{\lambda}^2\rho^2}\right)\right\rceil.
\end{align*}
Therefore the conditions in \eqref{eq:apprx} are satisfied with $(y, u) \coloneqq (y_k, u_k)$ in no more than
$k^*\geq 1$ iterations, where $k^*$ is as in \eqref{eq:kstar}.
\eproo

\section{A Tseng's modified forward-backward-forward algorithm for set-constrained quasiconvex optimization}
 \lab{sec:tseng}

Consider again the set-constrained optimization problem \eqref{eq:probm}, where, additionaly to Assumptions A1 and A2, we also assume that
\begin{itemize}
\item[A3.] \lab{ass:a4}
the gradient $\nabla f$ of $f$ is $L$-Lipschitz-continuous for an $L>0$;
\item[A4.] \lab{ass:a5} the orthogonal projection $P_C(x)$ of any $x\in \HH$ onto the closed and convex set $C$ is easy to compute.
\end{itemize}

\mgap

Also, let $\Omega$ be a closed and convex subset of $\HH$ such that $C\subseteq \Omega \subseteq K$, whose orthogonal projection $P_{\Omega}$ is also easy to evaluate.

\mgap

Next we present the main algorithm of this section, that is a version of the celebrated Tseng's modified FBF method \cite{Tse00, MS10} for solving the \emph{strongly quasiconvex} problem \eqref{eq:probm}. While Algorithm \ref{alg:main} is a theoretical method with a flexible iteration scheme \eqref{eq:wood}, Algorithm \ref{alg:tseng} below can be directly implemented (see also Section \ref{sec:ne} for the outcomes of an actual implementation of it, and Remark \ref{re1}$(iv)$ for additional comments on this issue). The main results of this section are Proposition \ref{pr:special}, in which we prove that Algorithm \ref{alg:tseng} is actually a special instance of Algorithm \ref{alg:main}, and Corollary \ref{cor:compt} and Proposition \ref{pr:compt}, on the (linear) convergence and iteration-complexity of Algorithm \ref{alg:tseng}.

\mgap

\begin{algorithm}[H] \label{alg:tseng}
\caption{A Tseng's modified FBF algorithm for solving the \emph{strongly quasiconvex} problem \eqref{eq:probm}}
\SetAlgoLined
\KwInput{$x_0 \in \HH$, $\sigma \in (0,1)$ and $\lambda = \sigma/L$}
\For{$k = 1, 2, \dots$}{
Let $x'_{k-1} = P_\Omega(x_{k-1})$ and compute
\begin{align} \lab{eq:tseng01}
\begin{aligned}
y_k &= P_C \big(x_{k-1} - \lambda \nabla f(x'_{k-1})\big),\\[2mm]
x_k &= y_k -\lambda\left(\nabla f(y_k) - \nabla f(x'_{k-1})\right).
\end{aligned}
\end{align}
  }
\end{algorithm}

\mgap
\mgap

\noindent
Next we make some remarks regarding Algorithm \ref{alg:tseng}.
\begin{remark}\label{re2}
\begin{enumerate}[label = (\roman*)]
\item The additional projection $x'_{k-1} = P_\Omega(x_{k-1})$ is necessary to ensure that $x'_{k-1}$ remains feasible
with respect to $K$ (recall that $C\subseteq \Omega \subseteq K$); otherwise it might become impossible to evaluate $\nabla f(x_{k-1})$ in the case where $x_{k-1}$ does not belong to $K$. Of course, when $f$ is defined on the whole space $\HH$, then one can simply choose $\Omega = \HH$ and $x'_{k-1} = x_{k-1}$, so no additional projection would be required in this case.

\item The stepsize choice $\lambda = \sigma/L \in (0, 1/L)$ is also standard in other first-order methods for smooth optimization like, for instance, the proximal-gradient method for convex optimization and its accelerated versions (see, e.g.,\cite{Nesterov2014Book}).
\item The cost of computing $y_k$ and $x_k$ as in \eqref{eq:tseng01} is dominated by the computation of one projection onto $C$ (we assumed to be easy to evaluate) as well as on two gradient evaluations of $f$, namely $\nabla f(y_k)$ and $\nabla f(x'_{k-1})$.
\item Algorithm \ref{alg:tseng} is motivated by (has the same iteration mechanism of) the celebrated Tseng's modified FBF method, originally proposed in~\cite{Tse00} and further studied, among other works, in \cite{MS10}, for solving structured monotone inclusions $0\in F(x) + B(x)$, where $F(\cdot)$ is monotone and Lipschitz-continuous and $B(\cdot)$ is a set-valued maximal monotone operator.
We emphasize that although \eqref{eq:vip} is also structued as $0\in F(x) + B(x)$, with $F\coloneq \nabla f$ and $B \coloneq N_C$, the original Tseng's FBF method cannot be directly applied to solve \eqref{eq:vip} because, in the setting of this paper, $F = \nabla f$ is not necessarily monotone as $f$ is assumed to be (smooth) strongly quasiconvex but not convex.
\end{enumerate}
\end{remark}
\mgap

Next we prove that Algorithm \ref{alg:tseng} is a special instance of Algorithm \ref{alg:main} for solving \eqref{eq:probm}, under Assumptions A1--A4 above. This will allow us to apply the main results of Section \ref{sec:main} (on convergence and iteration-complexity of Algorithm \ref{alg:main}) for Algorithm \ref{alg:tseng} -- see Corollary \ref{cor:compt} and Proposition \ref{pr:compt} below.

\bprop \lab{pr:special}
Consider the sequences $(x_k)_k$ and $(y_k)_k$ generated by \emph{Algorithm \ref{alg:tseng}} and define
\begin{align}\lab{def:uk}
u_k = \dfrac{1}{\lambda}(x_{k-1} - y_k) - \nabla f(x'_{k-1})\quad \mbox{for all}\quad k\geq 1.
\end{align}
Then, for all $k\geq 1$,
\begin{align} \lab{eq:inter}
u_k \in N_C(y_k),\quad \norm{\lambda \big(\nabla f(y_k) + u_k\big) + y_k - x_{k-1}}\leq  \sigma\norm{y_k - x_{k-1}}
\end{align}
and
\begin{align} \lab{eq:gremio}
 x_k = x_{k-1} - \lambda \big(\nabla f(y_k) + u_k\big).
\end{align}
In particular, \emph{Algorithm \ref{alg:tseng}} is a special instance of \emph{Algorithm \ref{alg:main}} with $\lambda_k= \lambda$ for all $k\geq 1$.
\eprop
\bproo Let $k\geq 1$.
Using the first identity in \eqref{eq:tseng01}, the fact that $P_C = (\lambda N_C + I)^{-1}$ and the definition of $u_k$ in \eqref{def:uk} we derive
the inclusion in \eqref{eq:inter}. To prove the inequality, note that
\begin{align*}
\norm{\lambda \big(\nabla f(y_k) + u_k\big) + y_k - x_{k-1}} = \lambda \norm{\nabla f(y_k) - \nabla f(x'_{k-1})}
 \leq \lambda L\norm{y_k - x'_{k-1}}
 &\leq \lambda L\norm{y_k - x_{k-1}}\\[2mm]
 & = \sigma\norm{y_k - x_{k-1}},
\end{align*}
where we have also used \eqref{def:uk}, Assumption A3, the facts that $y_k\in \Omega$ and $x'_{k-1} = P_\Omega(x_{k-1})$, the nonexpansiveness of the projection operator $P_\Omega$ and the stepsize choice $\lambda = \sigma/L$.

Further, \eqref{eq:gremio} is a direct consequence of the second identity in \eqref{eq:tseng01} and \eqref{def:uk}. Taking $\lambda_k= \lambda$ for all $k\geq 1$,
the last statement follows from \eqref{eq:inter} and \eqref{eq:gremio}, by taking into consideration the way Algorithm \ref{alg:main} is defined.
\eproo

\mgap

As mentioned before, the fact that Algorithm \ref{alg:tseng} is a special instance of Algorithm \ref{alg:main}, as proved in Proposition \ref{pr:special}, allows us to apply the main results of Section \ref{sec:main} for the iterative method proposed in  this section. These results will be summarized in Corollary \ref{cor:compt} and Proposition \ref{pr:compt}, in what follows.

\bcoro[On the linear convergence of Algorithm \ref{alg:tseng}]
\lab{cor:compt}
All statements in \emph{Propositions \ref{pr:linear}, \ref{pr:allrates}} and \emph{Corollary \ref{cor:rates}} hold true for the sequences generated by \emph{Algorithm \ref{alg:tseng}}, where $\underline\lambda \coloneqq \lambda = \sigma/L$
and
\begin{align}\lab{def:theta02}
\theta \coloneqq \left( \dfrac{1}{1 - \sigma^2} + \dfrac{L}{\sigma\gamma} \right)^{-1}\in (0, 1).
\end{align}
\ecoro
\bproo
By Proposition \ref{pr:special} we know that Algorithm \ref{alg:tseng} is a special instance of Algorithm \ref{alg:main} and, as a consequence of this fact, all statements in Propositions \ref{pr:linear}, \ref{pr:allrates} and Corollary \ref{cor:rates} hold true for the sequences generated by Algorithm \ref{alg:tseng}.
By taking $\underline\lambda \coloneqq \lambda = \sigma/L$, we easily see that $\theta$ as defined in \eqref{def:theta} collapses to the value given in \eqref{def:theta02}, which finishes the proof of the corollary.
\eproo

\mgap

\bprop[On the iteration-complexity of Algorithm \ref{alg:tseng} to find critical points]
\lab{pr:compt}
Consider \emph{Algorithm \ref{alg:tseng}} for solving \eqref{eq:probm}
\emph{(}under the Assumptions \emph{A1}--\emph{A4} above\emph{)} and let $d_0 \coloneqq \norm{x^* - x_0}$.
Then, for a given tolerance $\rho > 0$, \emph{Algorithm \ref{alg:tseng}} finds a pair $(y, u)\in \HH\times \HH$ satisfying \eqref{eq:apprx} in at most
\begin{align}\lab{eq:kstart}
k^* \coloneqq 1 + \left\lceil \left( \dfrac{1}{1 - \sigma^2} + \dfrac{L}{\sigma \gamma} \right) \log^+
\left(\left[\dfrac{1 + \sigma}{1 - \sigma}\right]\dfrac{L^2 d_0^2}{\sigma^2\rho^2}\right) \right\rceil
\end{align}
iterations.
\eprop
\bproo
The proof follows from Propositions \ref{pr:special} and \ref{pr:comp}.
\eproo

\mgap

\begin{remark}\lab{rm:tseng}
\emph{
If we assume that $\max\{\sigma^{-1}, (1 - \sigma)^{-1}\} = O(1)$, then it follows that the complexity bound as in
\eqref{eq:kstart} can be expressed as
\begin{align*}
O\left( 1 + \left\lceil \left(1 + \dfrac{L}{\gamma}\right) \log^+\left(\dfrac{Ld_0}{\rho}\right)\right\rceil\right).
\end{align*}
}
\end{remark}

\section{A relative-error HPE algorithm for composite strongly quasiconvex optimization}
\lab{sec:main02}

In this section, we consider the composite optimization problem
\begin{align} \label{eq:probn}
\displaystyle{\minimize_{x\in \HH} \big\{ f(x) + g(x)\big\}},
\end{align}
where the following \textit{standing hypotheses} are assumed to hold
\begin{itemize}
\item[B1.] 
the function $f\colon K\to \R$ is Fr\'echet differentiable and $\gamma$-\emph{strongly quasiconvex} on a closed and convex set $K\subseteq \HH$, and fulfills \eqref{eq1};
\item[B2.] 
the function $g\colon \dom g \to \R$ is convex lower semicontinuous, $\dom g \subseteq K$ and its subdifferential is \textit{uniformly bounded}
\end{itemize}

\begin{remark}\lab{rm:7}
A sufficient hypothesis for ensuring the uniform boundedness of $\partial g$ is the \textit{$\mathcal{M}$-Lipschitz-continuity} of $g$.
\end{remark}

In this section, we propose a HPE algorithm for solving \eqref{eq:probn} by determining critical points to it (i.e. elements $x\in \dom g$ satisfying \eqref{eq:critp}), see Algorithm \ref{alg:main02} below and the remarks following it. The main result on the rate of convergence of Algorithm \ref{alg:main02} will be presented in Proposition \ref{pr:comp_main02}, and a more concrete application (of both the latter algorithm and proposition) will be given in Section \ref{sec:tseng02}, where we derive a Tseng's modified FBF algorithm for solving \eqref{eq:probn} under the additional assumption that the gradient of $f$ is Lipschitz-continuous.

\mgap
\mgap

\begin{algorithm}[H] \label{alg:main02}
\caption{An inexact relative-error HPE algorithm for the solving composite \emph{strongly quasiconvex} problem \eqref{eq:probn}}
\SetAlgoLined
\KwInput{$x_0 \in \HH$ and $\sigma \in [0,1)$}
\For{$k = 1, 2,\dots$}{
 Choose $\lambda_k > 0$ and find a pair $(y_k, u_k)\in \HH\times \HH$ such that
  \begin{align}
\begin{aligned} \lab{eq:sword}
\begin{cases}
 u_k \in \partial g(y_k),\\[2mm]
 \norm{\lambda_k\big(\nabla f(y_k) + u_k\big) + y_k - x_{k-1}}\leq  \sigma\norm{y_k - x_{k-1}}.
\end{cases}
\end{aligned}
 \end{align}
\\
Set
\begin{align}\lab{eq:sword02}
 x_k = x_{k-1} - \lambda_k\big(\nabla f(y_k) + u_k\big).
\end{align}
 }
\end{algorithm}

\mgap
\mgap

\noindent
Next we make some remarks regarding Algorithm \ref{alg:main02}.
\begin{remark}\label{re3}
\begin{enumerate}[label = (\roman*)]
\item The only difference between Algorithm \ref{alg:main02} and Algorithm \ref{alg:main} is in the inclusions in \eqref{eq:sword}
and \eqref{eq:wood}, respectively. Analogously to Algorithm \ref{alg:main}, Algorithm \ref{alg:main02} is also a special instance of the more general HPE method for monotone inclusions (see Remark \ref{re1}$(i)$). However, we also emphasize here that, in principle, the HPE method does not work for solving \eqref{eq:probn}, because the set-valued map $T \coloneqq \nabla f + \partial g$ from the inclusion \eqref{eq:critp} is not monotone.
\item If $\sigma = 0$ in Algorithm \ref{alg:main02}, then it follows, via \eqref{eq:sword} and \eqref{eq:sword02}, that
\begin{align*}
u_k \in \partial g(x_k), \quad 0\in \lambda_k\left(\nabla f(x_k) + u_k)\right) + x_k - x_{k-1} = 0,
\end{align*}
which is a necessary optimality condition (see, e.g., \cite[Proposition 1.30(ii)]{Mordukhovich2018Book}) for characterizing the optimal solutions to the optimization problem
\begin{align}\lab{eq:prox_fg}
x_k \in \prox_{\lambda_k(f+g)}(K, x_{k-1}) \coloneqq \argmin_{x\in K}\left(f(x) + g(x) + \dfrac{1}{2\lambda_k}\normq{x - x_{k-1}}\right).
\end{align}
Hence, Algorithm \ref{alg:main02} is a generalization (more precisely, an inexact version) of the exact proximal point algorithm (as given in \eqref{eq:prox_fg}) for solving \eqref{eq:probn}.
\item Analogously to Algorithm \ref{alg:main} (see Remark \ref{re1}$(iii)-(iv)$), we note that Algorithm \ref{alg:main02} can in principle be used as a practical method, once an auxiliary algorithm is avaliable to compute a pair
$(y_k, u_k)$ satisfying \eqref{eq:sword}.
\end{enumerate}
\end{remark}
\mgap

We recall that Assumption B1 ensures that $f$ has a unique minimizer over $K$ (see, e.g., \cite[Theorem 3.1]{GLM26}), which we denote by $x^*$. First, we provide two technical results involving $x^*$, before deriving a rate of convergence for Algorithm \ref{alg:main02}.

\bprop
\lab{pr:main02prog}
Let $(x_k)_k$, $(y_k)_k$ and $(\lambda_k)_k$ be sequences generated by \emph{Algorithm \ref{alg:main02}}.
Then, for all $k\geq 1$,
\begin{align*}
\normq{x^* - x_{k-1}} - \normq{x^* - x_k} \geq (1 - \sigma^2)\normq{y_k - x_{k-1}}
- \dfrac{\lambda_k\, \mathcal{M}^2}{\gamma}.
\end{align*}
\eprop
\bproo
Similarly to the proof of Proposition \ref{pr:fejer} (see \eqref{eq:vasco} and \eqref{eq:flumi}) we have
\begin{align}
\lab{eq:vasco02}
\normq{x^* - x_{k-1}} - \normq{x^* - x_k}
\geq (1 - \sigma^2)\normq{y_k - x_{k-1}} + 2\lambda_k\inner{\nabla f(y_k) + u_k}{y_k - x^*}
\end{align}
and
\begin{align} \lab{eq:flumi02}
\inner{\nabla f(y_k)}{y_k - x^*}\geq \dfrac{\gamma}{2}\normq{x^* - y_k}.
\end{align}
On the other hand, by the Cauchy-Schwarz inequality, \eqref{eq:sword} and Assumption B2,
\begin{align} \lab{eq:flumi03}
\inner{u_k}{y_k - x^*}\geq -\norm{u_k}\norm{x^* - y_k}\geq -\mathcal{M}\norm{x^* - y_k}.
\end{align}
Putting \eqref{eq:flumi02} and \eqref{eq:flumi03} together, and using the Young inequality
$(\gamma/2 )a^2 - ab \geq -b^2/(2\gamma)$ with $a = \normq{x^* - y_k}$ and
$b = \mathcal{M}$, we find
\begin{align} \lab{eq:fortal}
\inner{\nabla f(y_k) + u_k}{y_k - x^*}\geq \dfrac{\gamma}{2}\normq{x^* - y_k} -\mathcal{M}\norm{x^* - y_k}\geq -\dfrac{\mathcal{M}^2}{2\gamma}.
\end{align}
To finish the proof of the proposition, just combine \eqref{eq:vasco02} and \eqref{eq:fortal}.
\eproo

\mgap

\bcoro
\lab{cor:main02prog}
Let $(x_k)_k$, $(y_k)_k$ and $(\lambda_k)_k$ be sequences generated by \emph{Algorithm \ref{alg:main02}} (under Assumptions \emph{B1} and \emph{B2}). Then, for all $k \geq 1$, one has
\begin{align}
(1 - \sigma^2)\sum_{j=1}^k\,\normq{y_j - x_{j-1}} + \normq{x^* - x_k}\leq
\normq{x^* - x_0} + \dfrac{\mathcal{M}^2}{\gamma}\sum_{j=1}^k\,\lambda_j.
\end{align}
\ecoro
\bproo
The proof follows directly from Proposition \ref{pr:main02prog} and a telescopic sum argument.
\eproo

\mgap

Next we present a result on the rate of convergence for Algorithm \ref{alg:main02}. For an application, we refer to Proposition \ref{pr:comp_tc} below on the iteration-complexity of a Tseng's modified FBF method for solving \eqref{eq:probn} -- see Algorithm \ref{alg:tsengc} below.

\bprop \lab{pr:comp_main02}
Let $(x_k)_k$, $(y_k)_k$ and $(\lambda_k)_k$ be sequences generated by \emph{Algorithm \ref{alg:main02}} (under Assumptions \emph{B1} and \emph{B2}) and assume that
\begin{align}
\lab{eq:def.sbar}
\overline s \coloneqq \sum_{j=1}^\infty\,\lambda_j < +\infty.
\end{align}
Then, for all $k \geq 1$, there exists $i\in \set{1,\dots, k}$ such that
\begin{align}\label{eq41}
\norm{y_i - x_{i-1}}\leq \dfrac{1}{\sqrt{k}}
\left(\sqrt{\dfrac{\normq{x^* - x_0} + \mathcal{M}^2 \overline s/\gamma}{1 - \sigma^2}}\,\right).
\end{align}
\eprop
\bproo
From Corollary \ref{cor:main02prog} and \eqref{eq:def.sbar} we obtain that for all $k\geq 1$ there exists
$i\in \set{1, \dots, k}$ such that
\[
 k\,\left(\min_{1\leq j\leq k}\,\normq{y_j - x_{j-1}}\right)\leq \dfrac{\normq{x^* - x_0} + \mathcal{M}^2 \overline s/\gamma}{1 - \sigma^2}.
\]
The result follows by choosing $i\in \set{1,\dots, k}$ such that
$\norm{y_i - x_{i-1}} = \min_{1\leq j\leq k}\,\norm{y_j - x_{j-1}}$.
\eproo

\begin{remark}
Even though the rate of convergence result provided in Proposition \ref{pr:comp_main02} involves the minimizer of $f$, one needs not determine it, as it is only used for providing the quantitative estimate in the right-hand side of \eqref{eq41}, where, in the left hand-side, we have the ``discrete velocity'' that, in principle, could be used to stop the algorithm, caracterizing $y_i$ as an approximate optimal solution to \eqref{eq:probn}. The same happens also later in Proposition \ref{pr:comp_tc}, Remark \ref{rm:tsengc} and Proposition \ref{pr:comp_main02ns}.
In Proposition \ref{pr:comp_tc}, this aspect is much more evident than in Proposition \ref{pr:comp_main02}, as the left-hand side of \eqref{eq:mouse} gives an approximate fixed point for the proximal operator of $g$ composed with the gradient step of $f$.
\end{remark}

\section{A Tseng's modified forward-backward-forward algorithm for composite quasiconvex optimization}
 \lab{sec:tseng02}

In this section, we consider the composite optimization problem \eqref{eq:probn}, where, additionaly to Assumptions B1 and B2, we also assume that
\begin{itemize}
\item[B3.]
the gradient $\nabla f$ of $f$ is $L$-Lipschitz-continuous;

\item[B4.] the proximal operator $\prox_{\lambda g}(x)$ of $g$ is easy to evaluate for any $x\in \HH$ and any $\lambda >0$.
\end{itemize}

Let $\Omega$ be a closed and convex subset of $\HH$ such that $\dom g\subseteq \Omega \subseteq K$ whose orthogonal projection $P_{\Omega}$ is also easy to evaluate.

\mgap

We propose a Tseng's modified FBF type algorithm for solving \eqref{eq:probn}, under Assumptions B1--B4 on the functions
$f$ and $g$. The main results of this section are Proposition \ref{pr:special02}, where we prove that Algorithm \ref{alg:tsengc} is a special instance of Algorithm \ref{alg:main02}, and Proposition \ref{pr:comp_tc} on the global convergence rates of Algorithm \ref{alg:tsengc} for determining approximate optimal solutions to \eqref{eq:probn}.

\mgap

\begin{algorithm}[H] \label{alg:tsengc}
\caption{A Tseng's modified forward-backward-forward algorithm for solving the \emph{strongly quasiconvex} composite optimization problem \eqref{eq:probn}}
\SetAlgoLined
\KwInput{$x_0 \in \HH$, $\sigma \in (0,1)$}
\For{$k = 1, 2, \dots$}{
Choose $\lambda_k \in (0,  \sigma/L]$, let $x'_{k-1} = P_\Omega(x_{k-1})$ and compute
\begin{align} \lab{eq:tseng01c}
\begin{aligned}
y_k &= \prox_{\lambda_k g} \big(x_{k-1} - \lambda_k \nabla f(x'_{k-1})\big),\\[2mm]
x_k &= y_k -\lambda_k\left(\nabla f(y_k) - \nabla f(x'_{k-1})\right).
\end{aligned}
\end{align}
  }
\end{algorithm}

\mgap
\mgap

\noindent
Next we make some remarks regarding Algorithm \ref{alg:tsengc}.
\begin{remark}\label{re4}
\begin{enumerate}[label = (\roman*)]
\item If $\dom g = \HH$, then it follows that $K = \Omega = \HH$ (see Assumptions B1--B4 above). In particular, in this case, $P_\Omega = I$ and so $x'_{k-1} = x_{k-1}$, i.e. no extra projection would be required in this case. See also Remark \ref{re2}$(i)$.
\item The implementation of \eqref{eq:tseng01c} depends, in particular, on the exact computation of proximal operator
$\prox_{\lambda g}$ of $g$. An interesting example is $g(x) = \mathcal{M}\norm{x}_1$, where $\mathcal{M} > 0$ and
$\norm{\cdot}_1$ denotes the $\ell^1$-norm in $\R^n$. In this case, it is well-known that, for every $x\in \R^n$, this proximal operator
has a closed-form solution (and it is known as the \textit{soft-thresholding operator}).
\item Analogously to Algorithm \ref{alg:tseng}, we have that Algorithm \ref{alg:tsengc} is motivated by the famous Tseng's modified FBF method for solving structured monotone inclusions $0\in F(x) + B(x)$, see Remark \ref{re2}$(iv)$.
\end{enumerate}
\end{remark}
\mgap

\bprop \lab{pr:special02}
Let $(x_k)_k$, $(x'_k)_k$, $(y_k)_k$ and $(\lambda_k)_k$ be sequences generated by \emph{Algorithm \ref{alg:tsengc}} and define
\begin{align}\lab{def:uk02}
u_k = \dfrac{1}{\lambda_k}(x_{k-1} - y_k) - \nabla f(x'_{k-1})\quad \mbox{for all}\quad k\geq 1.
\end{align}
Then, for all $k\geq 1$,
\begin{align} \lab{eq:inter02}
u_k \in \partial g(y_k),\quad \norm{\lambda_k \big(\nabla f(y_k) + u_k\big) + y_k - x_{k-1}}\leq  \sigma\norm{y_k - x_{k-1}}
\end{align}
and
\begin{align} \lab{eq:gremio02}
 x_k = x_{k-1} - \lambda_k \big(\nabla f(y_k) + u_k\big).
\end{align}
In particular, \emph{Algorithm \ref{alg:tsengc}} is a special instance of \emph{Algorithm \ref{alg:main02}}.
\eprop
\bproo
The proof follows the outline of the one of Proposition \ref{pr:special}, now using the fact that, for any $\lambda > 0$, we have
$\prox_{\lambda g} = (\lambda \partial g + I)^{-1}$.
\eproo

\mgap

Next is the main result on the global convergence rates for computing approximate optimal solutions to \eqref{eq:probn}, i.e. for approximating its critical points (see \eqref{eq:critp}). The necessary optimality condition \eqref{eq:critp} is, in this case, equivalent to
\begin{align} \lab{eq:garra}
 x = \prox_{\lambda g} (x - \lambda \nabla f(x)),
\end{align}
where $\lambda > 0$. In Proposition \ref{pr:comp_tc} below we are interested in estimating the number of iterations required by Algorithm \ref{alg:tsengc} to find, for a given tolerance $\rho >  0$, \textit{approximate critical points} to \eqref{eq:probn}, that are defined as vectors $x\in \HH$ fulfilling (see also Remark \ref{rm:tsengc} below)
\begin{align}\lab{eq:appr_fix}
\norm{x  - \prox_{\lambda g} (x - \lambda \nabla f(x))}\leq \rho.
\end{align}

\mgap

\bprop[Iteration-complexity of Algorithm \ref{alg:tsengc}]
\lab{pr:comp_tc}
Let $(x_k)_k$, $(x'_k)_k$, $(y_k)_k$ and $(\lambda_k)_k$ be the sequences generated by \emph{Algorithm \ref{alg:tsengc}}
(under Assumptions \emph{B1}--\emph{B4}), and assume that condition \eqref{eq:def.sbar} holds.
Then, for all $k \geq 1$, there exists $i\in \set{1,\dots, k}$ such that
\begin{align} \lab{eq:mouse}
\norm{ x_{i-1} - \emph{prox}_{\lambda_i g} \big(x_{i-1} - \lambda_i \nabla f(x'_{i-1})\big) }\leq
\dfrac{1}{\sqrt{k}}\left(\sqrt{\dfrac{\normq{x^* - x_0} + \mathcal{M}^2 \overline s/\gamma}{1 - \sigma^2}}\,\right).
\end{align}
\eprop
\bproo
The proof follows from Propositions \ref{pr:special02} and \ref{pr:comp_main02}, and the first identity in \eqref{eq:tseng01}.
\eproo

\mgap

\begin{remark}\lab{rm:tsengc}
\emph{
When $g$ is takes finite values on the whole space $\HH$, that is $\dom g = \HH$, then it follows that
$K = \Omega= \HH$ (see Assumptions B1 and B2), and, consequently,
$x'_{k-1} = x_{k-1}$ for all $k\geq 1$ in Algorithm \ref{alg:tsengc}. Condition \eqref{eq:mouse} then becomes
\begin{align*}
\norm{ x_{i-1} - \prox_{\lambda_i g} \big(x_{i-1} - \lambda_i \nabla f(x_{i-1})\big) }\leq
\dfrac{1}{\sqrt{k}}\left(\sqrt{\dfrac{\normq{x^* - x_0} + \mathcal{M}^2 \overline s/\gamma}{1 - \sigma^2}}\,\right),
\end{align*}
which ensures that, for a given tolerance $\rho > 0$, Algorithm \ref{alg:tsengc} finds $x\in \HH$ satisfying the stopping criterion \eqref{eq:appr_fix} in no more than
\begin{align*}
O\left(\dfrac{\normq{x^* - x_0} + \mathcal{M}^2 \overline s/\gamma}{\rho^2\,(1 - \sigma^2)}\,\right)
\end{align*}
iterations.
}
\end{remark}

\section{A relative-error HPE subgradient algorithm for nonsmooth set-constrained strongly quasiconvex optimization}\lab{sec:ns}

Like in Section~\ref{sec:main}, we consider the set-constrained optimization problem \eqref{eq:prob}, where we assume that
\begin{enumerate}
\item[C1.] the objective function $f\colon \HH \to \overline\R$ is proper, lower semicontinuous and $\gamma$-\emph{strongly quasiconvex} on a closed and convex subset $K$ of $\dom f$, fulfilling \eqref{eq1};
\item[C2.] the set $C \subseteq K$  is nonempty, closed and convex.
\end{enumerate}

\begin{remark}
  The assumptions C1 and C2 are sufficient to guarantee the feasibility of the optimization problem \eqref{eq:prob} and the existence of a unique optimal solution to it via \cite[Theorem 3.1]{GLM26}.
\end{remark}

In order to adapt Algorithm~\ref{alg:main} to the nonsmooth context, we employ the \textit{strong subdifferential}, introduced by Kabgani and Lara in~\cite{Kabgani2022}. This concept has been developed particularly for strongly quasiconvex functions. For completeness, we recall its definition.
\begin{definition}[Strong subdifferential]
  Let $f\colon \HH \to \overline\R$ be a proper function, $\beta > 0$, $\gamma \geq 0$, and $K \subseteq \HH$. The \textit{$(\beta, \gamma, K)$-strong subdifferential} of $f$ at $x \in \dom f \cap K$ is

  \begin{align*}
    \partial^{K}_{\beta, \gamma} f(x) =
    &\Big\{\xi\in \HH\colon\max\{f(x), f(y)\} \ge f(x) + \frac{\lambda}{\beta} \langle\xi, y - x\rangle \\
    &+ \frac{\lambda}{2} \left(\gamma - \frac{\lambda}{\beta} - \lambda\gamma\right)\|y - x\|^2, \forall y \in K, \forall \lambda \in [0, 1]\Big\}.
  \end{align*}
\end{definition}
\begin{remark}
Note that the strong subdifferential is not a direct extension of the convex subdifferential. Even for smooth convex functions, it can happen that $\partial f (x)\cap \partial f^K_{\beta, \gamma} (x)= \emptyset$ for some $x \in \dom f \cap K$ where both subdifferentials are nonempty.
\end{remark}

The justification for this definition can be traced to \cite[Proposition 7, Corollary 38, and Proposition 40]{Kabgani2022}, combined in the following statement.
\begin{proposition}\label{prop:fens}
Assume that C1 holds and $\beta > 0$. Then
  \begin{enumerate}
  \item $\forall N \subseteq K$, and $\forall x \in N$, $\emptyset \neq \partial^K_{\beta, \gamma}f(x) \subseteq \partial^N_{\beta, \gamma}f(x)$;
  \item $\forall x \in K$, and $\forall y \in S_{f(x)}f$ and $\forall \xi \in \partial^{S_{f(x)}f}_{\beta, \gamma}f(x)$,
    \begin{equation}
      \langle \xi, x - y \rangle \ge \frac{\gamma\beta}{2}\|x - y\|^2.
    \end{equation}
  \end{enumerate}
\end{proposition}

Employing the strong subdifferential, one can propose an inexact relative-error HPE algorithm for solving nonsmooth strongly quasiconvex optimization problems by suitably altering Algorithm~\ref{alg:main}.

\begin{algorithm}[H] \label{alg:ns}
\caption{An inexact relative-error HPE subgradient algorithm for solving the \emph{nonsmooth strongly quasiconvex} problem \eqref{eq:prob}}
\SetAlgoLined
\KwInput{$x_0 \in \HH$, $\sigma \in [0,1)$ and $\beta > 0$}
\For{$k = 1, 2,\dots$}{
 Choose $\lambda_k > 0$ and find a triplet $(y_k, u_k, \xi_k)\in \HH\times \HH\times \HH$ such that
  \begin{align}
\begin{aligned} \lab{eq:woodns}
\begin{cases}
 u_k \in N_C(y_k),\\[2mm]
 \xi_k \in \partial^{S_{f(y_k)}f}_{\beta, \gamma}f(y_k),\\[2mm]
 \norm{\lambda_k\big(\xi_k + u_k\big) + y_k - x_{k-1}}\leq  \sigma\norm{y_k - x_{k-1}}.
\end{cases}
\end{aligned}
 \end{align}
\\
Set
\begin{align}\lab{eq:woodns02}
 x_k = x_{k-1} - \lambda_k\big(\xi_k + u_k\big).
\end{align}
 }
\end{algorithm}

\begin{remark}
When $\sigma = 0$, after some parameter transformations, Algorithm \ref{alg:ns} can be seen as a variant of the subgradient projection method for solving \eqref{eq:prob} when the objective function is nonsmooth and strongly quasiconvex proposed in \cite[Algorithm 1]{CLM}.
\end{remark}

For the linear convergence result, we follow the same steps as in Section~\ref{sec:main}. First, we prove the Fej\'er monotonicity of the main sequence provided by Algorithm \ref{alg:ns}.
\bprop[Fej\'er-monotonicity]
\lab{pr:fejerns}
Let $(x_k)_k$, $(y_k)_k$, $(u_k)_k$, $(\lambda_k)_k$ and $(\xi_k)_k$ be the sequences generated by \emph{Algorithm \ref{alg:ns}} and assume that \eqref{ass:lamb} holds.  Then, for all $k\geq 1$,
\begin{align*}
\normq{x^* - x_{k-1}} - \normq{x^* - x_k} \geq (1 - \sigma^2)\normq{y_k - x_{k-1}} + \underline{\lambda} \gamma\beta
\normq{x^* - y_k}.
\end{align*}
\eprop
\bproo
Let $k\geq 1$. Like in the proof of Proposition~\ref{pr:fejer}, we can use elementary arguments to show that
\begin{align*}
  \normq{x^* - x_{k-1}} - \normq{x^* - x_k} = \normq{y_k - x_{k-1}} - \normq{y_k
  - x_k} + 2\inner{x_k - x_{k-1}}{x^* - y_k}.
\end{align*}
Next we use the definition of $x_k$ from~\eqref{eq:woodns02} and the inequality from~\eqref{eq:woodns} to obtain
\begin{equation}\label{eq:ns 1}
\normq{x^* - x_{k-1}} - \normq{x^* - x_k}
\geq (1 - \sigma^2)\normq{y_k - x_{k-1}} + 2\lambda_k\inner{\xi_k + u_k}{y_k - x^*}.
\end{equation}

Because $x^*$ is the unique optimal solution to \eqref{eq:prob} and $y_k \in C \subseteq K$, we know that $x^* \in S_{f(y_k)}f$ and, by \eqref{eq:woodns},
$\xi_k \in \partial^{S_{f(y_k)}}$, so by Proposition~\ref{prop:fens}
\begin{equation}\label{eq:fens}
  \inner{\xi_k}{y_k - x^*}\geq \dfrac{\gamma\beta}{2}\normq{x^* - y_k}.
\end{equation}
The argument from the proof of Proposition~\ref{pr:fejer} shows that \begin{align}\label{eq:same as smooth}
  \inner{u_k}{y_k - x^*}\geq 0.
\end{align}

Combining~\eqref{eq:fens} with~\eqref{eq:same as smooth} and~\eqref{eq:ns 1} finally gives
\begin{align*}
  \normq{x^* - x_{k-1}} - \normq{x^* - x_k}
  &\geq (1 - \sigma^2)\normq{y_k - x_{k-1}} + 2\lambda_k\inner{\xi_k + u_k}{y_k - x^*} \\
  &\geq (1 - \sigma^2)\normq{y_k - x_{k-1}} + 2\underline{\lambda}\inner{\xi_k + u_k}{y_k - x^*} \\
  &\geq (1 - \sigma^2)\normq{y_k - x_{k-1}} + 2\underline{\lambda}\inner{\xi_k}{y_k - x^*} \\
  &\geq (1 - \sigma^2)\normq{y_k - x_{k-1}} + \underline{\lambda}\gamma\beta\normq{x^* - y_k}.
\end{align*}
\eproo

Similarly, we obtain the linear convergence result using Lemma \ref{lm:min}.
\bprop[On the linear convergence of Algorithm \ref{alg:ns}]
\lab{pr:linearns}
Let the sequences $(x_k)_k$ and $(\lambda_k)_k$ be generated by \emph{Algorithm \ref{alg:ns}}, and assume that condition \eqref{ass:lamb} holds. Then, for all $k\geq 1$,
\begin{align*}
\normq{x^* - x_k}\leq (1 - \theta)\normq{x^* - x_{k-1}},
\end{align*}
where
\begin{align} \lab{def:thetans}
\theta \coloneqq
\dfrac{(1 - \sigma^2)\underline{\lambda}\gamma\beta}{1 - \sigma^2 + \underline{\lambda}\gamma\beta}\in (0, 1).
\end{align}
\eprop
\bproo
We reason as in the proof of Proposition~\ref{pr:linear}. Let $k\geq 1$. First, from the triangle inequality it is clear that
\begin{equation*}
  \norm{y_k - x_{k-1}} + \norm{x^* - y_k} \ge \norm{x^* - x_{k - 1}}.
\end{equation*}
Next, by using Lemma~\ref{lm:min} with $a=1-\sigma^2$, $b=\underline{\lambda}\gamma\beta$, $c=\normq{x^* - x_{k - 1}}$, $s=\normq{y_k - x_{k-1}}$
and $t=\norm{x^* - y_k}$, and Proposition~\ref{pr:fejerns}, i.e.,
\begin{align*}
\normq{x^* - x_{k-1}} - \normq{x^* - x_k} \geq (1 - \sigma^2)\normq{y_k - x_{k-1}} + \underline{\lambda} \gamma\beta
\normq{x^* - y_k},
\end{align*}
we conclude that
\begin{align*}
  \frac{(1 - \sigma^2)\underline{\lambda}\gamma\beta}{1 - \sigma^2 + \lambda\gamma\beta}\|x^* - x_{k-1}\|^2
  &\le (1 - \sigma^2)\normq{y_k - x_{k-1}} + \underline{\lambda} \gamma\beta \normq{x^* - y_k} \\
  &\le \normq{x^* - x_{k-1}} - \normq{x^* - x_k},
\end{align*}
and the result follows trivially by rearranging.
\eproo

As a final step, we prove the linear convergence of the ``shadow'' sequence $(y_k)_k$ and for the ``residuals'' $(\xi_k + u_k)_k$.

\bprop \lab{pr:allratesns}
Let $(x_k)_k$, $(y_k)_k$, $(u_k)_k$ and $(\xi_k)_k$ be sequences generated by \emph{Algorithm \ref{alg:ns}}, and assume that condition \eqref{ass:lamb} is verified. Then for all $k\geq 1$
\begin{enumerate}[label = \emph{(\alph*)}]
\item \lab{allrates:segns}
\begin{align*}
\norm{x^* - y_k}\leq \min\left\{\dfrac{1}{\sqrt{\underline{\lambda}\gamma\beta}}, 1 + \dfrac{1}{\sqrt{1 - \sigma^2}}\right\} \norm{x^* - x_{k-1}};
\end{align*}
\item \lab{allrates:terns}
\begin{align*}
  u_k\in N_C(y_k),\quad
  \xi_k \in \partial^{S_{f(y_k)f}}_{\beta, \gamma}f(y_k),
  \quad \norm{\xi_k + u_k}\leq \sqrt{\dfrac{1 + \sigma}{1 - \sigma}}\dfrac{\norm{x^* - x_{k-1}}}{\underline{\lambda}}.
\end{align*}
\end{enumerate}
\eprop
\bproo
The proof follows the lines of that of Proposition~\ref{pr:allrates}.

$(a)$ Rearranging Proposition \ref{pr:fejerns}, we get
\begin{equation}\label{eq:proof non smooth pair of equations}
 \norm{x^* - y_k}  \le \sqrt{\frac{1}{\underline{\lambda} \gamma\beta}} \norm{x^* - x_{k-1}}
 \quad
 \norm{y_k - x_{k-1}} \le \sqrt{\frac{1}{1 - \sigma^2}} \norm{x^* - x_{k-1}},
\end{equation}
and the triangle inequality yields
\begin{equation*}
  \norm{x^* - y_k} \le \left(1 + \frac{1}{1 - \sigma^2}\right)  \norm{x^* - x_{k-1}}
\end{equation*}
and the result follows.

$(b)$ The triangle inequality in~\eqref{eq:woodns} gives
\begin{equation*}
  \|\lambda_k(\xi_k + u_k)\| \le (1 + \sigma)\|y_k - x_{k - 1}\|,
\end{equation*}
while the bound on $\lambda > \underline{\lambda}$ and the second equation from~\ref{eq:proof non smooth pair of equations} yield
\begin{equation*}
  \|\xi_k + u_k\| \le \frac{1 + \sigma}{\underline{\lambda}\sqrt{1 - \sigma^2}}\|x^* - x_{k-1}\|,
\end{equation*}
completing the proof.
\eproo

In the rest of this section, we follow the outline in Section~\ref{sec:main} to obtain bounds on the iteration complexity of Algorithm~\ref{alg:ns}.

\bcoro[On the linear convergence of Algorithm \ref{alg:ns}]
\lab{cor:ratesns}
Let $(x_k)_k$, $(y_k)_k$, $(u_k)_k$, $(\lambda_k)_k$ and $(\xi_k)_k$ be the sequences generated by \emph{Algorithm \ref{alg:ns}}, let $\beta > 0$ as in
Algorithm~\ref{alg:ns}, $\theta\in (0, 1)$ as in \eqref{def:thetans} and let $d_0 \coloneqq \norm{x^* - x_0} $. Also, assume that condition \eqref{ass:lamb} holds. Then
\begin{enumerate}[label = \emph{(\alph*)}]
\item \lab{rates:segns}
for all $k\geq 0$,
\begin{align*}
\norm{x^* - x_k}\leq (1 - \theta)^{k/2}d_0;
\end{align*}
\item \lab{rates:terns}
for all $k\geq 1$,
\begin{align*}
\norm{x^* - y_k}\leq \min\left\{\dfrac{1}{\sqrt{\underline{\lambda}\gamma\beta}}, 1 + \dfrac{1}{\sqrt{1 - \sigma^2}}\right\} (1 - \theta)^{(k - 1)/2}\,d_0;
\end{align*}
\item \lab{rates:quans}
for all $k\geq 1$,
\begin{align*}
  u_k\in N_C(y_k),\quad
  \xi_k \in \partial^{S_{f(y_k)f}}_{\beta, \gamma}f(y_k),
  \quad \norm{\xi_k + u_k}\leq
\sqrt{\dfrac{1 + \sigma}{1 - \sigma}}\left(\dfrac{(1 - \theta)^{(k - 1)/2}}{\underline{\lambda}}\right)\,d_0.
\end{align*}
\end{enumerate}
\ecoro
\bproo
$(a)$ This is a direct consequence of Proposition \ref{pr:linearns} and the definition of $d_0$.

$(b)$ This one follows from $(a)$ and Proposition \ref{pr:allratesns}\emph{\ref{allrates:segns}}.

$(c)$ Combine $(a)$ and Proposition \ref{pr:allratesns}\emph{\ref{allrates:terns}}.
\eproo

\mgap

The next statement provides an iteration-complexity result regarding the capability of Algorithm \ref{alg:ns} to find \textit{approximate critical points} to \eqref{eq:probm}, that, for a given tolerance $\rho > 0$, are triplets $(y, u, \xi)\in \HH\times \HH \times \HH$ satisfying
\begin{align}\lab{eq:apprns}
  \xi \in \partial^{S_{f(y)f}}_{\beta, \gamma}f(y),\quad u\in N_C(y),\quad \norm{\xi + u}\leq \rho.
\end{align}

\bprop[On the iteration-complexity of Algorithm \ref{alg:ns} to find critical points to \eqref{eq:probm}]
\lab{pr:compns}
Consider \emph{Algorithm \ref{alg:ns}} for solving \eqref{eq:prob} \emph{(}under Assumptions \emph{C1} and \emph{C2}\emph{)}. Also, assume that condition \eqref{ass:lamb} holds for $(\lambda_k)_k$ and let $d_0 \coloneqq \norm{x^* - x_0}$. Then, for a given tolerance $\rho > 0$, \emph{Algorithm \ref{alg:main}} finds a
triplet $(y, u, \xi)\in \HH\times \HH \times \HH$ satisfying \eqref{eq:apprns} in at most
\begin{align*}
k^* \coloneqq 1 + \left\lceil \left( \dfrac{1}{1 - \sigma^2} + \dfrac{1}{\underline\lambda \gamma \beta} \right) \log^+
\left(\left[\dfrac{1 + \sigma}{1 - \sigma}\right]\dfrac{d_0^2}{\underline{\lambda}^2\rho^2}\right) \right\rceil
\end{align*}
iterations.
\eprop
\bproo
The proof follows the lines of that of Proposition~\ref{pr:comp}. Let $k\geq 1$.
Assume~\eqref{eq:apprns} does not hold and using Corollary~\ref{cor:ratesns} we obtain
\begin{equation*}
  \rho \le \|\xi_k + u_k\| \le \sqrt{\dfrac{1 + \sigma}{1 - \sigma}}\left(\dfrac{(1 - \theta)^{(k - 1)/2}}{\underline{\lambda}}\right)\,d_0
\end{equation*}
and direct computation implies the following upper bound for $k$
\begin{equation*}
  k \le 1 + \left\lceil \left( \dfrac{1}{1 - \sigma^2} + \dfrac{1}{\underline\lambda \gamma \beta} \right) \log^+
\left(\left[\dfrac{1 + \sigma}{1 - \sigma}\right]\dfrac{d_0^2}{\underline{\lambda}^2\rho^2}\right) \right\rceil,
\end{equation*}
providing the sought for contradiction.
\eproo

\section{An inexact relative-error HPE subgradient algorithm for solving the composite \emph{nonsmooth strongly quasiconvex} problem}\label{sec:nsc}

In this section we extend the algorithm from Section~\ref{sec:main02} for the situation when the involved strongly quasiconvex functions are nonsmooth. Consider the composite optimization problem \eqref{eq:probn}, where the following \textit{standing hypotheses} are assumed to hold
\begin{itemize}
\item[D1.] 
the function $f\colon \HH \to \overline\R$ is proper, lower semicontinuous and $\gamma$-\emph{strongly quasiconvex} on a closed and convex subset $K$ of $\dom f$;
\item[D2.] 
the function $g\colon \HH \to \overline\R$ is proper, convex, lower semicontinuous and $\dom g \subseteq K$, and $\partial g$ is uniformly bounded.
\end{itemize}

\mgap

The inexact relative-error HPE method we propose for solving \eqref{eq:probn} follows.

\begin{algorithm}[H] \label{alg:main02ns}
\caption{An inexact relative-error HPE subgradient algorithm for solving the composite \emph{nonsmooth strongly quasiconvex} problem \eqref{eq:probn}}
\SetAlgoLined
\KwInput{$x_0 \in \HH$ and $\sigma \in [0,1)$ and $\beta > 0$}
\For{$k = 1, 2,\dots$}{
 Choose $\lambda_k > 0$ and find a triplet $(y_k, u_k, \xi_k)\in \HH\times \HH \times \HH$ such that
  \begin{align}
\begin{aligned} \lab{eq:swordns}
\begin{cases}
 u_k \in \partial g(y_k),\\[2mm]
 \xi_k \in \partial^{S_{f(y_k)f}}_{\beta, \gamma}f(y_k),\\[2mm]
 \norm{\lambda_k\big(\xi_k + u_k\big) + y_k - x_{k-1}}\leq  \sigma\norm{y_k - x_{k-1}}.
\end{cases}
\end{aligned}
 \end{align}
\\
Set
\begin{align}\lab{eq:sword02ns}
 x_k = x_{k-1} - \lambda_k\big(\xi_k + u_k\big).
\end{align}
 }
\end{algorithm}

\mgap
\mgap

First, we provide two technical results involving $x^*$, before deriving a rate of convergence for Algorithm \ref{alg:main02ns}.

\bprop
\lab{pr:main02progns}
Let $(x_k)_k$, $(y_k)_k$, $(u_k)_k$, $(\xi_k)_k$ and $(\lambda_k)_k$ be the sequences generated by \emph{Algorithm \ref{alg:main02}}. Then, for all $k\geq 1$,
\begin{align*}
\normq{x^* - x_{k-1}} - \normq{x^* - x_k} \geq (1 - \sigma^2)\normq{y_k - x_{k-1}}
- \dfrac{\lambda_k\, \mathcal{M}^2}{\gamma\beta}.
\end{align*}
\eprop
\bproo
Let $k\geq 1$. Like in the proofs of Proposition~\ref{pr:main02prog} and Proposition~\ref{pr:fejerns}, we use elementary arguments to obtain
\begin{equation*}
\normq{x^* - x_{k-1}} - \normq{x^* - x_k}
\geq (1 - \sigma^2)\normq{y_k - x_{k-1}} + 2\lambda_k\inner{\xi_k + u_k}{y_k - x^*}.
\end{equation*}
Since $x^* \in S_{f(y_k)}f$, we can use Proposition~\ref{prop:fens} to
conclude
\begin{equation}\label{eq:cns 1}
  \inner{\xi_k}{y_k - x^*} \ge \frac{\gamma\beta}{2}\|y_k - x^*\|^2.
\end{equation}
From Assumption D2, we get
\begin{equation}
  \inner{u_k}{y_k - x^*} \ge -\mathcal{M}\|y_k - x^*\|,
\end{equation}
which, combined with~\eqref{eq:cns 1}, gives
\begin{equation*}
  \inner{\xi_k + u_k}{y_k - x^*} \ge
\frac{\gamma\beta}{2}\|y_k - x^*\|^2 -\mathcal{M}\|y_k - x^*\|.
\end{equation*}
Young's inequality yields
\begin{equation*}
  \inner{\xi_k + u_k}{y_k - x^*} \ge \frac{\mathcal{M}^2}{2\gamma\beta},
\end{equation*}
and elementary substitutions complete the proof.
\eproo

Combining a simple telescoping argument and Proposition \ref{pr:main02progns}, one derives the following statement.

\bcoro
\lab{cor:main02progns}
Let $(x_k)_k$, $(y_k)_k$, $(u_k)_k$, $(\xi_k)_k$ and $(\lambda_k)_k$ be the sequences generated by \emph{Algorithm \ref{alg:main02}}
(under Assumptions D1 and D2). Then, for all $k \geq 1$,
\begin{align}
(1 - \sigma^2)\sum_{j=1}^k\,\normq{y_j - x_{j-1}} + \normq{x^* - x_k}\leq
\normq{x^* - x_0} + \dfrac{\mathcal{M}^2}{\gamma\beta}\sum_{j=1}^k\,\lambda_j.
\end{align}
\ecoro

Finally, the rate of convergence for Algorithm \ref{alg:main02ns} follows.

\bprop \lab{pr:comp_main02ns}
Consider the sequences generated by \emph{Algorithm \ref{alg:main02ns}}
\emph{(}under Assumptions \emph{D1} and \emph{D2} above\emph{)} and assume that \eqref{eq:def.sbar} holds. Then, for all $k \geq 1$, there exists $i\in \set{1,\dots, k}$ such that
\begin{align}
\norm{y_i - x_{i-1}}\leq \dfrac{1}{\sqrt{k}}
\left(\sqrt{\dfrac{\normq{x^* - x_0} + \mathcal{M}^2 \overline s/\gamma}{1 - \sigma^2}}\,\right).
\end{align}
\eprop
\bproo
The proof follows the lines of that of Proposition~\ref{pr:comp_main02}. We use Corollary \ref{cor:main02progns} and \eqref{eq:def.sbar} to deduce the existence of
$i\in \set{1, \dots, k}$ such that
\[
 k\,\left(\min_{1\leq j\leq k}\,\normq{y_j - x_{j-1}}\right)\leq \dfrac{\normq{x^* - x_0} + \mathcal{M}^2 \overline s/ (\gamma\beta)}{1 - \sigma^2}.
\]
Choosing $i\in \set{1,\dots, k}$ such that
$\norm{y_i - x_{i-1}} = \min_{1\leq j\leq k}\,\norm{y_j - x_{j-1}}$
completes the proof.
\eproo

\mgap

\begin{remark}
We have not provided versions of Tseng's FBF algorithm for the nonsmooth case since the strong subdifferential of $f$ cannot be taken Lipschitz-continuous in the traditional sense because it is not a single-valued mapping, and an extension of the framework beyond that would surpass the goals of this work. The price to pay is that the nonsmooth algorithms are not immediately implementable. However, as the research on the strong subdifferential is in its early stages (recall that it has only been introduced in 2022, see \cite{Kabgani2022}, and the first algorithmic schemes involving it have recently appeared two years later in \cite{CLM}), we opted to include our iterative methods based on it in our work as we want to encourage its further study. Among the open questions regarding it we are aware of as byproducts of this study one can list providing an analytic or iterative way to determine the strong subdifferential of a given (strongly quasiconvex) function, and investigating what additional useful properties may it have, for instance, is there a type of Lipschitz-continuity that it satisfies (under weak, standard hypotheses)? Another subdifferential
that can be employed in subgradient algorithms in the nonsmooth case is Clarke's one, as suggested by the very recent work \cite{KLA}.
\end{remark}

\section{Numerical experiments}
\lab{sec:ne}

In order to validate our theoretical results, we implemented Algorithm~\ref{alg:tseng} for solving several strongly quasiconvex optimization problems.

\begin{example}
Consider the fractional programming problem
\begin{align} \lab{eq:probfrac}
\displaystyle{\minimize_{x\in C} f(x) := \frac{h(x)}{g(x)}},
\end{align}
where $h\colon\R^n\to\R$ is a $\gamma$-strongly convex quadratic function,
$g\colon\R^n \to \R$ an affine function, and for $\varepsilon_{\texttt{machine}} < m < M < +\infty$,
$C = \{x\in \R^n: ~m \le g(x) \le M\} \subseteq \dom f = \{x\in \R^n: ~g(x) \ne 0\}$. By $\varepsilon_{\texttt{machine}}$ we denote the \textit{machine epsilon}. The numbers $m, M$ are generated
such that $m - \varepsilon_{\texttt{machine}}$ and $M-m$ are uniformly distributed in $[0, 1]$ and we define the
set $\Omega = \{x\in \R^n : g(x) \ge \varepsilon_{\texttt{machine}}\}$, so that $C \subseteq \Omega \subseteq \dom f$.
In particular, we consider
$h(x) = \inner{Ax}{x} + \inner{a}{x} + \alpha$ and $g(x) = \inner{b}{x} + \beta$ where
$A = \sqrt{I_n + B^TB}$ and the (real) entries in $B \in \R^{n\times n}$, $a\in \R^n$, $\alpha \in \R$, $b\in \R^n$ and $\beta\in \R$ are sampled from independent $[0,1]$-uniform random variables.

This problem satisfies the assumptions in Section~\ref{sec:main} and
Section~\ref{sec:tseng}.
\begin{enumerate}
\item[A1.] Clearly, $f$ is differentiable on $K = \{x\in \R^n: 0 < g(x)\}$
  and~\cite[Proposition 4.1]{ILY} guarantees that it is $\gamma$-strongly quasiconvex on $K$.
\item[A2.] The set $C$ is clearly closed and convex.
\item[A3.] Because
  \begin{equation*}
    \nabla f(x) = \frac{h(x) \nabla g(x) - g(x) \nabla h(x)}{\normq{\nabla g(x)}}
  \end{equation*}
  for all $x\in \dom f$, we know that $\nabla f$ is Lipschitz-continuous.
\item[A4.] Using linear algebra, for $x\in \R^n$ one has
  \begin{equation*}
    P_c(x) = \left \{
      \begin{array}{ll}
        x - \frac{g(x) - M}{\normq{b}},& \text{ if } g(x) > M \\
        x - \frac{g(x) - m}{\normq{b}},& \text{ if } g(x) < m \\
        x, & \text{ otherwise.}
      \end{array}
      \right.
  \end{equation*}
\end{enumerate}

For the implementation, we have chosen $\sigma = 0.5$ and $\lambda = \sigma/(2(\|A\|/m + \varepsilon_{\texttt{machine}}))$. Figure \ref{fig:res} and Figure \ref{fig:res2} exhibit the linear convergence behavior of Algorithm~\ref{alg:tseng} employed for solving \eqref{eq:probfrac} for $n=10$ and $n=50$, respectively. One can note the rather similar design of the curves in both cases, as the behavior of the algorithm is not influenced by space dimension (in terms of iteration numbers). On the other hand, each iterate is, logically, more expensive when the dimension increases.

\begin{figure}[ht]
  \include{fig/example_1_10.tex}
  \caption{The results of Algorithm~\ref{alg:tseng} applied
    to~\eqref{eq:probfrac} with $n=10$, showing linear convergence of $(x_k)_k$
    and $(y_k)_k$ as predicted by     Proposition~\ref{pr:linear} and Corollary~\ref{cor:rates}}
    \label{fig:res}
\end{figure}

\begin{figure}[ht]
  \include{fig/example_1_50.tex}
  \caption{The results of Algorithm~\ref{alg:tseng} applied
    to~\eqref{eq:probfrac} with $n=50$,  showing linear convergence of $(x_k)_k$
    and $(y_k)_k$ as predicted by     Proposition~\ref{pr:linear} and Corollary~\ref{cor:rates}}
    \label{fig:res2}
\end{figure}

\begin{remark}
  Due to the presence of $\|g(x)\|^2$ in the denominator of $\nabla f(x)$, small but still positive values of $g$ can cause numerical instability in the implementation.
\end{remark}
\end{example}
\begin{example}
The next example, labeld as ``problem 2016'' in~\cite{WANG2026117491}, is
\begin{align} \lab{eq:prob2016}
\displaystyle{\minimize_{x_1, x_2 \in [-1, 1]}\left\{\frac{x_1 + x_2}{2.016 + x_1 + x_2} + 100x_1^2 + x_2^2\right\}}.
\end{align}
The objective is clearly differentiable on $K = \{(x_1, x_2) \in \mathbb{R}^2: -2.016 < x_1
+ x_2\} \supseteq [-1, 1]^2$. The strong quasiconvexity of the objective function follows
from~\cite[Theorem 4]{Hadjisavvas2026} (as far as we are aware, this example of a strongly quasiconvex function has not yet been mentioned in the literature) and direct computation shows that the gradient of the objective
is Lipschitz-continuous on its domain. The projection on $[-1, 1]^2$ is
trivially implementable.

We have used $\lambda = 0.005$ in the numerical experiment for solving \eqref{eq:prob2016} presented in Figure \ref{fig:res3}. There one can observe the linear convergence of $(\|x_{k+1} - x_k\|)_k$ and $(\|y_{k+1} - y_k\|)_k$,
as predicted by the theoretical result provided in Corollary \ref{cor:rates}.

\begin{figure}[ht]
  \include{fig/example_2.tex}
  \caption{The results of Algorithm~\ref{alg:tseng} applied
    to~\eqref{eq:prob2016},  showing linear convergence of $(x_k)_k$
    and $(y_k)_k$ as predicted by     Proposition~\ref{pr:linear} and Corollary~\ref{cor:rates}}
    \label{fig:res3}
\end{figure}
\end{example}

\begin{example}
We also consider the fractional problem considered in \cite{WANG2026117491}
\begin{align} \lab{eq:probfracq}
&\displaystyle{\minimize_{x \in \Omega} \frac{x^{\top}Ax + a^{\top} x + \alpha}{-x^{\top}Bx + b^{\top} x
  + \beta}}\\
& \text{s. t. } x^{\top}D_ix + d_i^{\top} x + \delta_i,\ i \in \set{1,\dots,m},
\end{align}
where all the matrices $A, B, D_1, \dots, D_m\in \R^n$ are symmetric and positive definite, $a, b, d_i\in \R^n$, $i\in \set{1,\dots,m}$, $\alpha, \beta, \delta_i\in \R$, $i\in \set{1,\dots,m}$. The components
of the matrices and vectors were randomly generated, following the same procedure
as in~\cite{WANG2026117491}.

On $\Omega = \{x \in \mathbb{R}^n: -x^{\top}Bx + b^{\top} x + \beta > 0\}$, the objective function is smooth and
strongly quasiconvex thanks to \cite[Corollary 4.1]{ILY}. To determine the projections on $\Omega$ and $C$ we consider quadratically constrained optimization subproblems and we use \textsc{Ipopt} (\cite{Ipopt}) and \textsc{JuMP} (\cite{JuMP}) to solve them.

In all the numerical experiments, we used $\lambda=0.0001$. Figures \ref{fig:res4}, \ref{fig:res5}
and \ref{fig:res6} showcase the eventual linear convergence of Algorithm~\ref{alg:tseng}, regardless of the dimension of the problem and of the complexity of the constraint set, measured by the number of defining quadratic inequalities.

\begin{figure}[ht]
  \include{fig/example_3_5_5_0.0001.tex}
  \caption{The results of Algorithm~\ref{alg:tseng} applied
    to~\eqref{eq:probfrac} with $n=5$, $m=5$ and $\lambda=0.0001$, showing linear convergence of $(x_k)_k$
    and $(y_k)_k$ as predicted by     Proposition~\ref{pr:linear} and Corollary~\ref{cor:rates}}
    \label{fig:res4}
\end{figure}

\begin{figure}[ht]
  \include{fig/example_3_10_10_0.0001.tex}
  \caption{The results of Algorithm~\ref{alg:tseng} applied
    to~\eqref{eq:probfrac} with $n=10$, $m=10$ and $\lambda=0.0001$, showing linear convergence of $(x_k)_k$
    and $(y_k)_k$ as predicted by     Proposition~\ref{pr:linear} and Corollary~\ref{cor:rates}}
    \label{fig:res5}
\end{figure}

\begin{figure}[ht]
  \include{fig/example_3_50_10_0.0001.tex}
  \caption{The results of Algorithm~\ref{alg:tseng} applied
    to~\eqref{eq:probfrac} with $n=50$, $m=10$ and $\lambda=0.0001$, showing linear convergence of $(x_k)_k$
    and $(y_k)_k$ as predicted by     Proposition~\ref{pr:linear} and Corollary~\ref{cor:rates}}
    \label{fig:res6}
\end{figure}
\end{example}

\mgap

\noindent \textbf{Acknowledgments.} Part of this work was realized while M. M. A. was visiting S.-M. G. and T. P., under partial financial support of ``Brazilian-French Network in Mathematics'', which is gratefully acknowledged. The work of M. M. A. was partially supported by CNPq grant 308036/2021-2, CNPq grant 403197/2025-2, and Funda\c{c}\~ao
de Amparo a Pesquisa e Inova\c{c}\~ao do Estado de Santa Catarina (FAPESC), Edital 21/2024, Grant 2024TR002238. S.-M. G. and T. P. acknowledge travel support by ECOS-SUD Program (project number PC24E12/C24E06).

\bibliographystyle{plain}
\bibliography{prox}

\end{document}